\documentclass[reqno]{amsart}
\usepackage{amssymb,mathtools}
\usepackage{booktabs}
\usepackage[colorlinks=true,linkcolor=blue,citecolor=blue,urlcolor=blue]{hyperref}

\newtheorem{theorem}{Theorem}[section]
\newtheorem{lemma}[theorem]{Lemma}
\newtheorem{proposition}[theorem]{Proposition}
\newtheorem{corollary}[theorem]{Corollary}
\newtheorem{conjecture}[theorem]{Conjecture}
\theoremstyle{definition}
\newtheorem{definition}[theorem]{Definition}
\theoremstyle{remark}
\newtheorem{remark}[theorem]{Remark}

\allowdisplaybreaks[4]
\numberwithin{equation}{section}

\newcommand{\N}{\mathbb{N}}
\newcommand{\R}{\mathbb{R}}

\newcommand{\E}{\mathbb{E}}
\newcommand{\td}{\mathop{}\!\mathrm{d}}
\DeclareMathOperator{\te}{e}
\DeclareMathOperator{\ti}{i}

\begin{document}

\title[Normalized remainders of $\ln\Gamma$, $\psi$, and $\psi^{(k)}$]
{On normalized remainders in the asymptotic expansions of the logarithm of the gamma function and of the polygamma functions}

\author[F. Qi]{Feng Qi}
\address{17709 Sabal Court, University Place, Dallas, TX 75252-8024, USA}
\email{\href{mailto:qifeng618@gmail.com}{qifeng618@gmail.com}}
\urladdr{\url{https://orcid.org/0000-0001-6239-2968}}



\begin{abstract}
For $k\in\{-1,0\}\cup\N$ and $m\in\N_0$, let $T_{k,m}$ be the normalized remainder of order $m$ in the asymptotic expansion at $x=\infty$ of $\ln\Gamma(x)$ when $k=-1$, of $\psi(x)$ when $k=0$, and of $(-1)^{k-1}\psi^{(k)}(x)$ when $k\in\N$. We show that $T_{k,m}(x)$ is the expectation of $h_m\bigl(\frac{G}{x}\bigr)$, where $G$ is a gamma random variable with shape parameter $2m+k+2$ and $h_m(t)=T_{2m+1}\bigl[\frac{t}{\te^t-1}\bigr]$ is the normalized remainder in the Maclaurin series of the generating function for the Bernoulli numbers. Combining this representation with a partial-fraction expansion of $h_m$, we prove that $0<T_{k,m}<1$; that $T_{k,m}$ is strictly increasing in $x$ and strictly decreasing in $k$ and in $m$; that $T_{k,m}(s^{-1/2})$ and $\frac{T_{k,m+1}(s^{-1/2})}{T_{k,m}(s^{-1/2})}$ are Stieltjes functions of $s$; and that $T_{k,m}$ obeys an exact shift law in $m$ and an exact derivative law in $k$. We also prove that $\frac{T_{k+1,m}}{T_{k,m}}$ is strictly increasing, that $T_{k,m}$ is strictly logarithmically concave, that $T_{k,0}$ is strictly concave, and that $T_{k,m}$ has exactly one inflection point for $m\in\N$. For $m=0$, we show that $1-T_{k,0}$ is completely monotonic if and only if $k\in\{-1,0,1\}$, and that $-\ln T_{k,0}$ is completely monotonic for these $k$; in particular, $x$ times Binet's function is a Bernstein function. Finally, we show that $\ln T_{k,m}$ has no Maclaurin series at the origin, that its asymptotic expansion at infinity diverges and has coefficients of alternating sign, and we conjecture that $-\ln T_{k,m}$ is completely monotonic for all $k$ and $m$. We also bound the completely monotonic degrees of the remainders themselves: the degree lies between $2m+k-1$ and $2m+k$ for $m\in\N$, and equals $k+1$ for $m=0$ and $k\in\{-1,0,1\}$. These bounds disprove several conjectured values of these degrees.
\end{abstract}

\thanks{This paper was typeset using \AmS-\LaTeX.}

\maketitle

\section{Introduction}

\subsection{Normalized remainders}
Throughout this paper, we use the notation
\[
\N=\{1,2,\dots\},\quad \N_0=\N\cup\{0\},\quad \omega_j=2\pi j,\quad\text{and}\quad (a)_n=a(a+1)\dotsm(a+n-1).
\]
We denote by $B_n$ the Bernoulli numbers, by $\zeta$ the Riemann zeta function, by $\Gamma$ the gamma function, and by $\psi=\frac{\Gamma'}{\Gamma}$ the digamma function. Recall that $\operatorname{sgn}B_{2n}=(-1)^{n-1}$ for $n\in\N$, and that
\begin{equation}\label{zeta-bernoulli}
\frac{B_{2n}}{(2n)!}=(-1)^{n-1}\frac{2}{(2\pi)^{2n}}\zeta(2n), \quad n\in\N;
\end{equation}
see~\cite[pp.~807\nobreakdash--808, Section~23.2]{abram}.

\begin{definition}[{\cite[Definition~12.1]{Qi-chapter}}]\label{def:qi}
Let $f$ be infinitely differentiable near $0$, let $S_n(x)$ be the $n$th partial sum of its Maclaurin series, and suppose that $f^{(n+1)}(0)\ne0$. The function
\[
T_n[f(x)]=\frac{(n+1)!}{f^{(n+1)}(0)}\frac{f(x)-S_n(x)}{x^{n+1}},\quad x\ne0,
\]
with $T_n[f(0)]=1$, is called the $n$th normalized remainder of $f$.
\end{definition}

The word ``normalized'' refers to the value $1$ at the origin. Results on $T_n[f]$ for $f$ among $\te^x$, $\sin x$, $\cos x$, $\tan x$, $\ln\sec x$, $\arcsin x$, $\arctan x$, $\frac{x}{\te^x-1}$, and other elementary functions are surveyed in~\cite[Section~12.3]{Qi-chapter}.

\subsection{The generating function for the Bernoulli numbers}
For $m\in\N_0$ and $t\in\R$, let
\begin{equation*}
r_m(t)=\frac{t}{\te^t-1}-1+\frac{t}{2}-\sum_{n=1}^m\frac{B_{2n}}{(2n)!}t^{2n}
\end{equation*}
and
\begin{equation}\label{eq:hm}
h_m(t)=\frac{(2m+2)!}{B_{2m+2}}\frac{r_m(t)}{t^{2m+2}},
\end{equation}
with $h_m(0)=1$. Since the Maclaurin series of $\frac{t}{\te^t-1}$ contains no odd powers $t^{2n+1}$ with $n\in\N$, we have
\[
h_m(t)=T_{2m+1}\biggl[\frac{t}{\te^t-1}\biggr].
\]
\par
In~\cite{ZYQ}, Zhang, Yang, and Qi proved that, for $m\in\N$, the function $h_m$ is positive and decreasing on $(0,\infty)$, and that the ratio $\frac{h_m}{h_{m+1}}$ is increasing on $(0,\infty)$. In~\cite{QiB}, the author derived the partial-fraction expansion
\begin{equation}\label{eq:hclosed}
h_m(t)=\sum_{j=1}^\infty\frac{p_{m,j}\omega_j^2}{t^2+\omega_j^2},
\end{equation}
where
\[
p_{m,j}=\frac{1}{j^{2m+2}\zeta(2m+2)},
\]
and used it to recover and strengthen the results of~\cite{ZYQ}, to settle the two questions raised in~\cite[Remarks~5 and~6]{ZYQ}, and to establish further shape properties of $h_m$. The results of~\cite{QiB} that we need are collected in Proposition~\ref{prop:hm} below.

\subsection{\texorpdfstring{Normalized remainders of $\ln\Gamma$, $\psi$, and $\psi^{(k)}$}{Normalized remainders of ln Gamma, psi, and the polygamma functions}}
For $k\in\{-1,0\}\cup\N$ and $n\in\N$, let
\begin{equation}\label{eq:cn}
c_{k,n}=B_{2n}\frac{(2n+k-1)!}{(2n)!},
\end{equation}
so that $c_{-1,n}=\frac{B_{2n}}{2n(2n-1)}$ and $c_{0,n}=\frac{B_{2n}}{2n}$. For $m\in\N_0$ and $x>0$, define
\begin{align}
R_{-1,m}(x)&=\ln\Gamma(x)-\biggl(x-\frac12\biggr)\ln x+x-\frac12\ln(2\pi)-\sum_{n=1}^m\frac{c_{-1,n}}{x^{2n-1}},\label{eq:R-1}\\
R_{0,m}(x)&=\ln x-\psi(x)-\frac{1}{2x}-\sum_{n=1}^m\frac{c_{0,n}}{x^{2n}},\label{eq:R0}\intertext{and}
R_{k,m}(x)&=(-1)^{k-1}\psi^{(k)}(x)-\frac{(k-1)!}{x^k}-\frac{k!}{2x^{k+1}}-\sum_{n=1}^m\frac{c_{k,n}}{x^{2n+k}},\quad k\in\N.\label{eq:Rk}
\end{align}
Throughout the paper, we write
\begin{equation*}
a=a(k,m)=2m+k+2,
\end{equation*}
so that $a\in\N$ and $a\ge2m+1$. The normalized remainders studied in this paper are
\begin{equation}\label{eq:T}
T_{k,m}(x)=\frac{x^{a}}{c_{k,m+1}}R_{k,m}(x)=\frac{(2m+2)!}{(2m+k+1)!}\frac{x^{a}}{B_{2m+2}}R_{k,m}(x),\quad x>0.
\end{equation}

\begin{remark}\label{rem:qi}
The functions $T_{k,m}$ are normalized remainders in the sense of Definition~\ref{def:qi}, but of asymptotic rather than convergent expansions. Put $u=\frac1x$, and let
\begin{align*}
f_{-1}(u)&=\ln\Gamma\biggl(\frac1u\biggr)-\biggl(\frac1u-\frac12\biggr)\ln\frac1u+\frac1u-\frac12\ln(2\pi),\\
f_0(u)&=-\ln u-\psi\biggl(\frac1u\biggr), \intertext{and} 
f_k(u)&=(-1)^{k-1}\psi^{(k)}\biggl(\frac1u\biggr)
\end{align*}
for $k\in\N$. As $u\to0^+$, the function $f_k$ has the divergent asymptotic expansion
\[
f_k(u)\sim
\begin{dcases}
\sum_{n=1}^\infty c_{-1,n}u^{2n-1}, & k=-1;\\
\frac{u}{2}+\sum_{n=1}^\infty c_{0,n}u^{2n}, & k=0;\\
(k-1)!u^k+\frac{k!}{2}u^{k+1}+\sum_{n=1}^\infty c_{k,n}u^{2n+k}, & k\in\N,
\end{dcases}
\]
in which the coefficients of $u^{2n+k+1}$ vanish for $n\in\N$. If these coefficients are used in place of $\frac{f_k^{(j)}(0)}{j!}$ in Definition~\ref{def:qi}, then
\[
T_{k,m}\biggl(\frac1u\biggr)=T_{2m+k+1}[f_k(u)].
\]
For instance, $$T_{-1,m}(x)=T_{2m}\biggl[f_{-1}\biggl(\frac1x\biggr)\biggr]\quad \text{and}\quad T_{0,m}(x)=T_{2m+1}\biggl[f_0\biggl(\frac1x\biggr)\biggr].$$ 
Theorem~\ref{thm:infty} below shows that $$\lim_{x\to\infty}T_{k,m}(x)=1,$$ as the normalization requires.
\par
The sign of $R_{0,m}$ in~\eqref{eq:R0} is chosen so that $R_{0,m}=-R_{-1,m}'$; see Theorem~\ref{thm:laplace}. With the opposite sign, $T_{0,m}(x)$ would tend to $-1$ rather than to $1$ as $x\to\infty$.
\end{remark}

\subsection{Function classes}
To state our results, we recall the following notions.

\begin{definition}[\cite{comgam1, SSV, Widder}]
Let $I\subseteq\R$ be an interval.
\begin{enumerate}
\item
A function $f$ is said to be completely monotonic on $I$ if it is infinitely differentiable on $I$ and
\[
(-1)^nf^{(n)}(x)\ge0, \quad n\in\N_0,\quad x\in I.
\]
\item
A positive function $f$ is said to be logarithmically completely monotonic on $I$ if it is infinitely differentiable on $I$ and
\[
(-1)^n[\ln f(x)]^{(n)}\ge 0, \quad n\in\N,\quad x\in I.
\]
\end{enumerate}
\end{definition}

Every logarithmically completely monotonic function is completely monotonic; see~\cite[Theorem~1]{comgam1} and~\cite{Berg}. By Bernstein's theorem~\cite[Chapter~IV, Theorem~12b]{Widder}, a function $f$ is completely monotonic on $(0,\infty)$ if and only if
\begin{equation}\label{eq:bernstein}
f(x)=\int_{[0,\infty)}\te^{-xt}\td\mu(t),\quad x>0,
\end{equation}
for some positive measure $\mu$.

\begin{definition}[\cite{SSV}]
Let $f$ be a function on $(0,\infty)$.
\begin{enumerate}
\item
The function $f$ is called a Bernstein function if $f\ge0$ and $f'$ is completely monotonic on $(0,\infty)$.
\item
The function $f$ is called a Stieltjes function if
\begin{equation*}
f(s)=\frac{\alpha}{s}+\beta+\int_{(0,\infty)}\frac{\td\sigma(\lambda)}{s+\lambda}
\end{equation*}
for some constants $\alpha,\beta\ge0$ and some positive measure $\sigma$ satisfying
\[
\int_{(0,\infty)}\frac{\td\sigma(\lambda)}{1+\lambda}<\infty.
\]
\item
The function $f$ is called a complete Bernstein function if
\begin{equation}\label{CBF-rep}
f(s)=\alpha+\beta s+\int_{(0,\infty)}\frac{s}{s+\lambda}\td\tau(\lambda)
\end{equation}
for some constants $\alpha,\beta\ge0$ and some positive measure $\tau$ satisfying
\[
\int_{(0,\infty)}\frac{\td\tau(\lambda)}{1+\lambda}<\infty.
\]
In~\eqref{CBF-rep}, the constant $\alpha$ equals $\lim_{s\to0^+}f(s)$.
\end{enumerate}
\end{definition}

The following notion measures complete monotonicity more finely.

\begin{definition}[\cite{MahmoudQi, Qi2015-MIA, Qi203391}]
Let $f$ be a completely monotonic function on $(0,\infty)$, and let $f(\infty)=\lim_{x\to\infty}f(x)$. If, for some $r\in[0,\infty)$, the function $x^r[f(x)-f(\infty)]$ is completely monotonic on $(0,\infty)$, but $x^{r+\varepsilon}[f(x)-f(\infty)]$ is not completely monotonic on $(0,\infty)$ for any $\varepsilon>0$, then the number $r$ is called the completely monotonic degree of $f$ with respect to $x\in(0,\infty)$, and we write $\deg_{\mathrm{cm}}^x[f(x)]=r$. If $x^r[f(x)-f(\infty)]$ is completely monotonic on $(0,\infty)$ for every $r\in\R$, then we write $\deg_{\mathrm{cm}}^x[f(x)]=\infty$.
\end{definition}

The following facts about Stieltjes functions are standard.

\begin{lemma}[{\cite{Berg}, \cite[Chapters~6 and~7]{SSV}}]\label{lem:stieltjes}
Let $f\not\equiv0$ be a Stieltjes function. Then
\begin{enumerate}
\item\label{st1}
the function $f$ is logarithmically completely monotonic, hence completely monotonic, on $(0,\infty)$;
\item
the function $\frac{1}{f}$ is a complete Bernstein function;
\item\label{st3}
there exists a measurable function $\eta\colon(0,\infty)\to[0,1]$ such that
\[
-[\ln f(s)]'=\int_0^\infty\frac{\eta(\lambda)}{(s+\lambda)^2}\td\lambda,\quad s>0.
\]
\end{enumerate}
\end{lemma}

\subsection{Main results}
The starting point of this paper is the gamma-mixture representation
\begin{equation}\label{eq:mixture-intro}
T_{k,m}(x)=\E\biggl[h_m\biggl(\frac{G_a}{x}\biggr)\biggr],\quad G_a\sim\mathrm{Gamma}(a,1),
\end{equation}
established in Theorem~\ref{thm:mixture} below. Together with~\eqref{eq:hclosed}, it reduces most questions about $T_{k,m}$ to questions about $h_m$. Our main results can be summarized as follows.

\begin{theorem}\label{main-thm}
Let $k\in\{-1,0\}\cup\N$ and $m\in\N_0$, and let $a=2m+k+2$. Then the following statements hold.
\begin{enumerate}
\item\label{m1}
The inequality $0<T_{k,m}<1$ is valid on $(0,\infty)$. The function $T_{k,m}$ is strictly increasing on $(0,\infty)$, from $0$ to $1$, and we have $T_{k+1,m}<T_{k,m}$ and $T_{k,m+1}<T_{k,m}$ on $(0,\infty)$.
\item\label{m2}
The functions
\[
s\mapsto T_{k,m}\bigl(s^{-1/2}\bigr)\quad\text{and}\quad s\mapsto\frac{T_{k,m+1}(s^{-1/2})}{T_{k,m}(s^{-1/2})}
\]
are Stieltjes functions. In particular, the ratio $\frac{T_{k,m+1}}{T_{k,m}}$ is strictly increasing on $(0,\infty)$, and the function $\frac{T_{k,m}(x)}{x^2}$ is strictly decreasing on $(0,\infty)$.
\item\label{m3}
For $x>0$, we have the exact shift law and the exact derivative law
\[
T_{k,m}(x)=1-\mu_{k,m,1}\frac{T_{k,m+1}(x)}{x^2}\quad\text{and}\quad T_{k+1,m}(x)=T_{k,m}(x)-\frac{x}{a}T_{k,m}'(x),
\]
where $\mu_{k,m,1}>0$ is given by~\eqref{eq:mu1}.
\item\label{m4}
The ratio $\frac{T_{k+1,m}}{T_{k,m}}$ is strictly increasing on $(0,\infty)$, and the function $T_{k,m}$ is strictly logarithmically concave on $(0,\infty)$.
\item\label{m5}
The function $T_{k,0}$ is strictly concave on $(0,\infty)$. For $m\in\N$, the function $T_{k,m}$ has exactly one inflection point on $(0,\infty)$; it is strictly convex to the left of this point and strictly concave to the right of it.
\item\label{m6}
The function $1-T_{k,0}$ is completely monotonic on $(0,\infty)$ if and only if $k\in\{-1,0,1\}$. For these $k$, the function $-\ln T_{k,0}$ is completely monotonic on $(0,\infty)$. For $m\in\N$, the function $1-T_{k,m}$ is not completely monotonic on $(0,\infty)$.
\item\label{m7}
The function $\ln T_{k,m}$ has no Maclaurin series at $x=0$. Its asymptotic expansion 
$$\ln T_{k,m}(x)\sim\sum_{\ell=1}^\infty d_{k,m,\ell}x^{-2\ell},\quad x\to\infty$$ 
diverges for every $x$, and its coefficients satisfy $(-1)^\ell d_{k,m,\ell}>0$ for $\ell\in\N$.
\item\label{m8}
Let 
$$
D_{k,m}=\deg_{\mathrm{cm}}^x\bigl[(-1)^mR_{k,m}(x)\bigr].$$ 
Then $D_{k,0}=k+1$ for $k\in\{-1,0,1\}$, and
\[
\max\{0,a-3\}\le D_{k,m}\le
\begin{dcases}
a-1, & m=0;\\
a-2, & m\in\N.
\end{dcases}
\]
The upper inequality is strict if $m\ge2$, or if $m\in\{0,1\}$ and $k\ge2$.
\end{enumerate}
\end{theorem}

Item~\eqref{m1} is proved in Theorem~\ref{thm:basic}, Item~\eqref{m2} in Theorems~\ref{thm:stieltjes} and~\ref{thm:ratio} and Corollary~\ref{cor:stieltjes}, Item~\eqref{m3} in Theorems~\ref{thm:shift} and~\ref{thm:klaw}, Item~\eqref{m4} in Theorem~\ref{thm:kratio} and Corollary~\ref{cor:order2}, Item~\eqref{m5} in Theorems~\ref{thm:concave} and~\ref{thm:inflection}, Item~\eqref{m6} in Proposition~\ref{prop:convex} and Theorems~\ref{thm:bernstein} and~\ref{thm:mainm0}, Item~\eqref{m7} in Proposition~\ref{prop:lnT} and Theorem~\ref{thm:dsigns}, and Item~\eqref{m8} in Theorem~\ref{thm:degree}. All proofs are given without computer assistance.
\par
In Section~\ref{sec:conj}, we pose the conjecture that $-\ln T_{k,m}$ is completely monotonic on $(0,\infty)$ for all $k$ and $m$. Theorem~\ref{main-thm} establishes it for $m=0$ and $k\in\{-1,0,1\}$, and, for all $k$ and $m$, up to the derivative of order two. We also reformulate the conjecture as the nonnegativity of a sine transform, and we verify it for every single term of the mixture~\eqref{eq:mixture-intro}.
\par
Item~\eqref{m8} bears on a family of conjectures on completely monotonic degrees of these remainders, posed in~\cite{Qi-Liu} and modified in~\cite{MahmoudQi}; see Remark~\ref{rem:qi-conj}. It proves the lower bound $a-3$ in all cases, which is the conjectured value for $m\ge2$; it shows that the conjectured values fail for $m\in\{0,1\}$ and $k\ge2$; and, together with the numerical evidence in Section~\ref{sec:degree}, suggests that they also fail for $m\ge2$.

\section{Preliminaries}

In this section, we collect the properties of $h_m$ that we need, and we prove two auxiliary lemmas.

\subsection{\texorpdfstring{Properties of $h_m$}{Properties of h\_m}}
For $m\in\N_0$ and $\ell\in\N_0$, let
\begin{equation*}
\nu_{m,\ell}=\frac{\zeta(2m+2\ell+2)}{\zeta(2m+2)(2\pi)^{2\ell}}=(-1)^\ell\frac{(2m+2)!\,B_{2m+2\ell+2}}{(2m+2\ell+2)!\,B_{2m+2}}>0,
\end{equation*}
where the second expression follows from~\eqref{zeta-bernoulli}, and let
\begin{equation}\label{Cm:eq}
C_m=\frac{4\pi^2\zeta(2m)}{\zeta(2m+2)}=-\frac{(2m+2)(2m+1)B_{2m}}{B_{2m+2}},\quad m\in\N.
\end{equation}
For $s\ge0$, put
\begin{equation*}
F_m(s)=h_m\bigl(\sqrt{s}\,\bigr)=\sum_{j=1}^\infty\frac{p_{m,j}\omega_j^2}{s+\omega_j^2}.
\end{equation*}

\begin{proposition}[\cite{QiB}]\label{prop:hm}
Let $m\in\N_0$.
\begin{enumerate}
\item\label{h1}
For $t\in\R$, we have
\[
r_m(t)=2(-1)^mt^{2m+2}\sum_{j=1}^\infty \frac{1}{\omega_j^{2m}(t^2+\omega_j^2)},
\]
the expansion~\eqref{eq:hclosed} holds, and $\sum_{j=1}^\infty p_{m,j}=1$.
\item\label{h2}
We have $(-1)^mr_m(t)>0$ and $0<h_m(t)<1$ for $t>0$. The function $h_m$ is strictly decreasing on $(0,\infty)$ with $\lim_{t\to\infty}h_m(t)=0$, and $F_m$ is a Stieltjes function with $F_m(0)=1$. The function $t^2h_m(t)$ is strictly increasing on $(0,\infty)$; its limit at $\infty$ is $C_m$ for $m\in\N$ and $\infty$ for $m=0$.
\item\label{h3}
For $t\in\R$, we have the exact shift law
\begin{equation}\label{eq:hshift}
h_m(t)=1-\nu_{m,1}t^2h_{m+1}(t),
\end{equation}
where
\[
\nu_{m,1}=\frac{1}{(2m+3)(2m+4)}\biggl|\frac{B_{2m+4}}{B_{2m+2}}\biggr|.
\]
\item\label{h4}
The function $s\mapsto\frac{h_{m+1}(\sqrt{s}\,)}{h_m(\sqrt{s}\,)}$ is a Stieltjes function, and $h_{m+1}<h_m$ on $(0,\infty)$.
\item\label{h5}
For $t>0$ and $n\in\N$, there exists $\vartheta_n(t)\in(0,1)$ such that
\begin{equation}\label{eq:henv}
h_m(t)=\sum_{\ell=0}^{n-1}(-1)^\ell\nu_{m,\ell}t^{2\ell}+(-1)^n\vartheta_n(t)\nu_{m,n}t^{2n}.
\end{equation}
\item\label{h6}
The function $\phi_m(t)=\frac{th_m'(t)}{h_m(t)}$ is strictly decreasing on $(0,\infty)$; that is, $h_m$ is strictly geometrically concave on $(0,\infty)$.
\item\label{h7}
Let \[M_m(t)=-t^2h_m'(t).\] The function $M_0$ is strictly increasing on $(0,\infty)$, from $0$ to $6$. For $m\in\N$, the function $M_m$ is strictly geometrically concave on $(0,\infty)$, and it is unimodal with $M_m(0^+)=M_m(\infty)=0$.
\end{enumerate}
\end{proposition}

\begin{proof}
Items~\eqref{h1}, \eqref{h2}, \eqref{h3}, and~\eqref{h4} are~\cite[Theorem~2.1, Corollary~3.1, Proposition~3.3, and Theorem~3.5]{QiB}, respectively. Items~\eqref{h6} and~\eqref{h7} are~\cite[Theorems~6.5 and~6.6]{QiB}. For Item~\eqref{h5}, it is shown in~\cite[Section~5]{QiB} that
\[
h_m(t)-\sum_{\ell=0}^{n-1}(-1)^\ell\nu_{m,\ell} t^{2\ell}=(-1)^nt^{2n}\sum_{j=1}^\infty\frac{p_{m,j}}{\omega_j^{2n-2}(t^2+\omega_j^2)}.
\]
The last series is positive and smaller than $\sum_{j=1}^\infty\frac{p_{m,j}}{\omega_j^{2n}}=\nu_{m,n}$, which gives~\eqref{eq:henv}.
\end{proof}

Recall~\cite[p.~156]{Niculescu} that a positive function $f$ on $(0,\infty)$ is called strictly geometrically concave if $z\mapsto\ln f(\te^z)$ is strictly concave on $\R$.
\par
We shall also use the following consequences of~\eqref{eq:hclosed}. Differentiating termwise, we obtain
\begin{equation*}
M_m(t)=2t^3\sum_{j=1}^\infty\frac{p_{m,j}\omega_j^2}{(t^2+\omega_j^2)^2},\quad t>0.
\end{equation*}
Hence $M_m(t)=2\nu_{m,1}t^3+O(t^5)$ as $t\to0$, and, by monotone convergence~\cite[Theorem~1.26]{Rudin-3rd-1987}, the function $tM_m(t)$ increases to $2C_m$ as $t\to\infty$ for $m\in\N$. Moreover, since $B_2=\frac16$, we have
\begin{equation}\label{eq:h0}
h_0(t)=\frac{6}{t}-\frac{12}{t^2}+\frac{12}{t(\te^t-1)}
\quad\text{and}\quad
th_0(t)=6-12\biggl(\frac1t-\frac{1}{\te^t-1}\biggr)\in(0,6)
\end{equation}
for $t>0$, because $h_0>0$ and $\te^t-1>t$.

\subsection{Two auxiliary lemmas}
The first lemma is elementary.

\begin{lemma}\label{lem:cs}
Let
\[
f(s)=\int_{(0,\infty)}\frac{\td\sigma(\lambda)}{s+\lambda}
\]
be a Stieltjes function with $\sigma\ne0$. Then $\frac{1}{f}$ is concave on $(0,\infty)$, and it is strictly concave unless $\sigma$ is a point mass. Consequently, if the limit $L=\lim_{s\to0^+}\frac{1}{f(s)}$ exists, then the function
\[
s\mapsto\frac{1}{s}\biggl[\frac{1}{f(s)}-L\biggr]
\]
is nonincreasing on $(0,\infty)$, and it is strictly decreasing unless $\sigma$ is a point mass.
\end{lemma}

\begin{proof}
Let $X=\frac{1}{s+\lambda}$. Differentiation under the integral sign gives $$f'=-\int X^2\td\sigma\quad \text{and}\quad f''=2\int X^3\td\sigma.$$ Hence
\[
\biggl(\frac{1}{f}\biggr)''=\frac{2(f')^2-ff''}{f^3}=\frac{2}{f^3}\biggl[\biggl(\int X^2\td\sigma\biggr)^2-\int X\td\sigma\int X^3\td\sigma\biggr]\le0
\]
by the Cauchy--Schwarz inequality applied to $X^2=X^{1/2}X^{3/2}$. Equality would force $X^{1/2}$ and $X^{3/2}$ to be proportional $\sigma$-almost everywhere, which happens only if $\sigma$ is a point mass. A concave function $g$ on $(0,\infty)$ with $g(0^+)=L$ extends to a concave function on $[0,\infty)$, so its slope $\frac{g(s)-L}{s}$ from the origin is nonincreasing, and strictly decreasing when $g$ is strictly concave.
\end{proof}

The second lemma is a monotonicity rule for ratios of integrals; see~\cite[Lemma~9]{Qi-CR} and~\cite[Lemma~2]{ZYQ}.

\begin{lemma}\label{lem:rule}
Let $U,V>0$ on $(\alpha,\beta)$, let $W(t,s)>0$ for $t\in(\alpha,\beta)$ and $s$ in an open interval $J$, and suppose that $W$ is differentiable in $s$ and that $\int_\alpha^\beta WU\td t$ and $\int_\alpha^\beta WV\td t$ may be differentiated in $s$ under the integral sign. Put $\ell(t,s)=\frac{\partial}{\partial s}\ln W(t,s)$ and
\[
\mathcal{R}(s)=\frac{\int_\alpha^\beta W(t,s)U(t)\td t}{\int_\alpha^\beta W(t,s)V(t)\td t},\quad s\in J.
\]
If $\ell(\cdot,s)$ and $\frac{U}{V}$ are both strictly increasing, or both strictly decreasing, on $(\alpha,\beta)$, then $\mathcal{R}$ is strictly increasing on $J$. If one of them is strictly increasing and the other strictly decreasing, then $\mathcal{R}$ is strictly decreasing on $J$.
\end{lemma}

\begin{proof}
With $\rho=\frac{U}{V}$, the numerator of $\mathcal{R}'$ is
\begin{multline*}
\int_\alpha^\beta\!\!\int_\alpha^\beta W(t,s)W(\tau,s)[\ell(t,s)-\ell(\tau,s)]U(t)V(\tau)\td t\td\tau\\
=\frac12\int_\alpha^\beta\!\!\int_\alpha^\beta W(t,s)W(\tau,s)V(t)V(\tau)[\ell(t,s)-\ell(\tau,s)][\rho(t)-\rho(\tau)]\td t\td\tau,
\end{multline*}
by symmetrization in $(t,\tau)$. Under either hypothesis, the integrand has a fixed strict sign off the diagonal $t=\tau$.
\end{proof}

\section{Integral representations}

In this section, we express $R_{k,m}$ as a Laplace transform and $T_{k,m}$ as a gamma mixture of $h_m$.

\begin{theorem}\label{thm:laplace}
Let $k\in\{-1,0\}\cup\N$ and $m\in\N_0$. For $x>0$, we have
\begin{equation}\label{eq:Rlaplace}
R_{k,m}(x)=\int_0^\infty t^{k-1}r_m(t)\te^{-xt}\td t.
\end{equation}
Consequently, we have $R_{k+1,m}=-R_{k,m}'$, and the function $(-1)^mR_{k,m}$ is completely monotonic on $(0,\infty)$.
\end{theorem}

\begin{proof}
By Proposition~\ref{prop:hm}\eqref{h1}, we have
\[
0\le r_0(t)=\frac{t}{2}\coth\frac{t}{2}-1\le\min\biggl\{\frac{t^2}{12},\frac{t}{2}\biggr\},\quad t\ge0,
\]
because $2\sum_{j=1}^\infty\frac{1}{\omega_j^2}=\frac{1}{12}$. So, for $x\ge x_0>0$, all integrands below are dominated by integrable functions, and differentiation under the integral sign in $x$ is legitimate.
\par
Since
\[
\biggl(\frac12-\frac1t+\frac{1}{\te^t-1}\biggr)\frac1t=\frac{r_0(t)}{t^2},
\]
Binet's first formula~\cite[Section~12.31]{WW}
\[
\ln\Gamma(x)=\biggl(x-\frac12\biggr)\ln x-x+\frac12\ln(2\pi)+\int_0^\infty\biggl(\frac12-\frac1t+\frac{1}{\te^t-1}\biggr)\frac{\te^{-xt}}{t}\td t
\]
is~\eqref{eq:Rlaplace} for $(k,m)=(-1,0)$. Differentiating once gives~\eqref{eq:Rlaplace} for $(k,m)=(0,0)$, because
\[
\frac{\td}{\td x}\biggl[\biggl(x-\frac12\biggr)\ln x-x\biggr]=\ln x-\frac{1}{2x}.
\]
Differentiating $k$ more times gives~\eqref{eq:Rlaplace} for $(k,0)$, because
\[
(-1)^k\biggl[\ln x-\psi(x)-\frac{1}{2x}\biggr]^{(k)}=(-1)^{k-1}\psi^{(k)}(x)-\frac{(k-1)!}{x^k}-\frac{k!}{2x^{k+1}}.
\]
For general $m$, subtract
\[
\frac{B_{2n}}{(2n)!}\int_0^\infty t^{2n+k-1}\te^{-xt}\td t=\frac{c_{k,n}}{x^{2n+k}},\quad 1\le n\le m.
\]
The identity $R_{k+1,m}=-R_{k,m}'$ is then immediate from~\eqref{eq:Rlaplace}. Since $(-1)^mr_m\ge0$ by Proposition~\ref{prop:hm}\eqref{h2}, the complete monotonicity follows from~\eqref{eq:bernstein}; compare~\cite{Alzer, Koumandos}. The required proof is completed.
\end{proof}

\begin{theorem}\label{thm:mixture}
Let $k\in\{-1,0\}\cup\N$ and $m\in\N_0$, let $a=2m+k+2$, and let $G_a\sim\mathrm{Gamma}(a,1)$ be a random variable with density
\[
\gamma_a(u)=\frac{u^{a-1}\te^{-u}}{\Gamma(a)},\quad u>0.
\]
Then, for $x>0$, we have
\begin{multline}\label{eq:mixture}
T_{k,m}(x)=\frac{x^a}{\Gamma(a)}\int_0^\infty t^{a-1}h_m(t)\te^{-xt}\td t\\
=\int_0^\infty h_m\biggl(\frac{u}{x}\biggr)\gamma_a(u)\td u=\E\biggl[h_m\biggl(\frac{G_a}{x}\biggr)\biggr]
\end{multline}
and
\begin{equation}\label{eq:mixture2}
T_{k,m}(x)=\sum_{j=1}^\infty p_{m,j}\E\biggl[\frac{\omega_j^2x^2}{G_a^2+\omega_j^2x^2}\biggr].
\end{equation}
\end{theorem}

\begin{proof}
Substitute $$r_m(t)=\frac{B_{2m+2}}{(2m+2)!}t^{2m+2}h_m(t)$$ into~\eqref{eq:Rlaplace}, use~\eqref{eq:T} and $(2m+k+1)!=\Gamma(a)$, and change variables by $t=\frac{u}{x}$. This gives~\eqref{eq:mixture}. Then insert~\eqref{eq:hclosed} and use Tonelli's theorem to obtain~\eqref{eq:mixture2}.
\end{proof}

\section{Positivity, monotonicity, and ordering}

In this section, we prove Item~\eqref{m1} of Theorem~\ref{main-thm}.

\begin{theorem}\label{thm:basic}
Let $k\in\{-1,0\}\cup\N$ and $m\in\N_0$. Then
\begin{enumerate}
\item\label{b1}
the inequality $0<T_{k,m}<1$ is valid on $(0,\infty)$, with $\lim_{x\to0^+}T_{k,m}(x)=0$ and $\lim_{x\to\infty}T_{k,m}(x)=1$;
\item\label{b2}
the function $T_{k,m}$ is strictly increasing on $(0,\infty)$;
\item\label{b3}
the inequality $T_{k+1,m}<T_{k,m}$ is valid on $(0,\infty)$;
\item\label{b4}
the inequality $T_{k,m+1}<T_{k,m}$ is valid on $(0,\infty)$.
\end{enumerate}
\end{theorem}

\begin{proof}
Items~\eqref{b1} and~\eqref{b2} follow from~\eqref{eq:mixture} and Proposition~\ref{prop:hm}\eqref{h2}, by dominated convergence~\cite[Theorem~1.34]{Rudin-3rd-1987}.
\par
For Item~\eqref{b3}, let $Y\sim\mathrm{Exp}(1)$ be independent of $G_a$. Then $$G_a+Y\sim\mathrm{Gamma}(a+1,1)$$ and $G_a+Y>G_a$. Since $h_m$ is strictly decreasing, we obtain
\[
T_{k+1,m}(x)=\E\biggl[h_m\biggl(\frac{G_a+Y}{x}\biggr)\biggr]<\E\biggl[h_m\biggl(\frac{G_a}{x}\biggr)\biggr]=T_{k,m}(x).
\]
\par
For Item~\eqref{b4}, note that $a(k,m+1)=a+2$. By Proposition~\ref{prop:hm}\eqref{h4} and by Item~\eqref{b3} applied twice, we obtain
\[
T_{k,m+1}(x)=\E\biggl[h_{m+1}\biggl(\frac{G_{a+2}}{x}\biggr)\biggr]<\E\biggl[h_m\biggl(\frac{G_{a+2}}{x}\biggr)\biggr]<\E\biggl[h_m\biggl(\frac{G_a}{x}\biggr)\biggr]=T_{k,m}(x).
\]
The proof is complete.
\end{proof}

\section{A Stieltjes structure and two exact laws}

In this section, we prove Items~\eqref{m2} and~\eqref{m3} of Theorem~\ref{main-thm}. For $s>0$, let
\[
\Phi_{k,m}(s)=T_{k,m}\bigl(s^{-1/2}\bigr).
\]

\begin{theorem}\label{thm:stieltjes}
Let $k\in\{-1,0\}\cup\N$ and $m\in\N_0$. Then $\Phi_{k,m}$ is a Stieltjes function. More precisely,
\[
\Phi_{k,m}(s)=\int_{(0,\infty)}\frac{\td\sigma_{k,m}(\lambda)}{s+\lambda},\quad s>0,
\]
where the positive measure $\sigma_{k,m}$ is determined by
\[
\int_{(0,\infty)}\varphi(\lambda)\td\sigma_{k,m}(\lambda)=\sum_{j=1}^\infty p_{m,j}\E\biggl[\frac{\omega_j^2}{G_a^2}\varphi\biggl(\frac{\omega_j^2}{G_a^2}\biggr)\biggr]
\]
for nonnegative measurable functions $\varphi$. The measure $\sigma_{k,m}$ is absolutely continuous, so it is not a point mass. Moreover, $\Phi_{k,m}(0^+)=1$, the function $\Phi_{k,m}$ is completely monotonic and logarithmically completely monotonic on $(0,\infty)$, and $\frac{1}{\Phi_{k,m}}$ is a complete Bernstein function.
\end{theorem}

\begin{proof}
By~\eqref{eq:mixture2}, we have
\[
\Phi_{k,m}(s)=\sum_{j=1}^\infty p_{m,j}\E\biggl[\frac{\omega_j^2/G_a^2}{s+\omega_j^2/G_a^2}\biggr],
\]
which is the stated representation. The measure $\sigma_{k,m}$ is the law of the random variable $\frac{\omega_J^2}{G_a^2}$, where $J$ is independent of $G_a$ with $\mathbb{P}(J=j)=p_{m,j}$, weighted by the value of that variable. Since $G_a$ has a density, so does $\sigma_{k,m}$. Furthermore,
\[
\int_{(0,\infty)}\frac{\td\sigma_{k,m}(\lambda)}{1+\lambda}=\Phi_{k,m}(1)\le1
\quad\text{and}\quad
\Phi_{k,m}(0^+)=\lim_{x\to\infty}T_{k,m}(x)=1,
\]
by Theorem~\ref{thm:basic}. The remaining assertions follow from Lemma~\ref{lem:stieltjes}.
\end{proof}

\begin{theorem}[Exact shift law in $m$]\label{thm:shift}
Let $k\in\{-1,0\}\cup\N$ and $m\in\N_0$. For $x>0$, we have
\begin{equation}\label{eq:Tshift}
T_{k,m}(x)=1-\mu_{k,m,1}\frac{T_{k,m+1}(x)}{x^2},
\end{equation}
where
\begin{equation}\label{eq:mu1}
\mu_{k,m,1}=(a)_2\nu_{m,1}=\frac{a(a+1)\zeta(2m+4)}{4\pi^2\zeta(2m+2)}=-\frac{a(a+1)B_{2m+4}}{(2m+3)(2m+4)B_{2m+2}}>0.
\end{equation}
\end{theorem}

\begin{proof}
By~\eqref{eq:R-1}, \eqref{eq:R0}, and~\eqref{eq:Rk}, we have
\[
R_{k,m}(x)=\frac{c_{k,m+1}}{x^{a}}+R_{k,m+1}(x).
\]
Multiplying by $\frac{x^a}{c_{k,m+1}}$ and using~\eqref{eq:T} for $T_{k,m+1}$, whose exponent is $a+2$, we obtain
\[
T_{k,m}(x)=1+\frac{c_{k,m+2}}{c_{k,m+1}}\frac{T_{k,m+1}(x)}{x^2}.
\]
By~\eqref{eq:cn}, we have
\[
\frac{c_{k,m+2}}{c_{k,m+1}}=\frac{B_{2m+4}}{B_{2m+2}}\frac{(2m+2)!\,(a+1)!}{(2m+4)!\,(a-1)!}=-\mu_{k,m,1}.
\]
The zeta form of $\mu_{k,m,1}$ follows from~\eqref{zeta-bernoulli}.
\end{proof}

\begin{theorem}[Exact derivative law in $k$]\label{thm:klaw}
Let $k\in\{-1,0\}\cup\N$ and $m\in\N_0$, and let $a=2m+k+2$. For $x>0$, we have
\begin{equation}\label{eq:klaw}
T_{k+1,m}(x)=T_{k,m}(x)-\frac{x}{a}T_{k,m}'(x),
\end{equation}
equivalently,
\[
\frac{T_{k+1,m}(x)}{T_{k,m}(x)}=1-\frac{x[\ln T_{k,m}(x)]'}{a}.
\]
\end{theorem}

\begin{proof}
Write $T_{k,m}(x)=K_ax^aR_{k,m}(x)$ with $K_a=\frac{1}{c_{k,m+1}}$. By Theorem~\ref{thm:laplace}, we have
\[
T_{k+1,m}(x)=K_{a+1}x^{a+1}R_{k+1,m}(x)=-K_{a+1}x^{a+1}R_{k,m}'(x)
\]
and
\[
-R_{k,m}'(x)=\frac{aT_{k,m}(x)-xT_{k,m}'(x)}{K_ax^{a+1}}.
\]
Finally, we obtain $$\frac{K_{a+1}}{K_a}=\frac{c_{k,m+1}}{c_{k+1,m+1}}=\frac{1}{a}$$ by~\eqref{eq:cn}. The proof is thus complete.
\end{proof}

\begin{corollary}\label{cor:stieltjes}
Let $k\in\{-1,0\}\cup\N$ and $m\in\N_0$.
\begin{enumerate}
\item\label{s1}
The function $\frac{T_{k,m}(x)}{x^2}$ is strictly decreasing on $(0,\infty)$; equivalently, $$0<x[\ln T_{k,m}(x)]'<2, \quad x>0.$$
\item\label{s2}
For $x>0$, we have
\[
\max\biggl\{0,\frac{a-2}{a}\biggr\}<\frac{T_{k+1,m}(x)}{T_{k,m}(x)}<1.
\]
\item\label{s3}
For $x>0$, we have $$1-\frac{\mu_{k,m,1}}{x^2}<T_{k,m}(x)<1,$$ and the function
\[
x^2[1-T_{k,m}(x)]=\mu_{k,m,1}T_{k,m+1}(x)
\]
increases strictly from $0$ to $\mu_{k,m,1}$ on $(0,\infty)$.
\end{enumerate}
\end{corollary}

\begin{proof}
For Item~\eqref{s1}, note that, with $s=x^{-2}$,
\[
\frac{T_{k,m}(x)}{x^2}=s\Phi_{k,m}(s)=\int_{(0,\infty)}\frac{s}{s+\lambda}\td\sigma_{k,m}(\lambda)
\]
is strictly increasing in $s$. Item~\eqref{s2} follows from Item~\eqref{s1}, Theorem~\ref{thm:basic}\eqref{b3}, and~\eqref{eq:klaw}. Item~\eqref{s3} follows from~\eqref{eq:Tshift} and Theorem~\ref{thm:basic}.
\end{proof}

\begin{theorem}\label{thm:ratio}
Let $k\in\{-1,0\}\cup\N$ and $m\in\N_0$. Then the function
\[
s\mapsto\frac{T_{k,m+1}(s^{-1/2})}{T_{k,m}(s^{-1/2})}
\]
is a Stieltjes function. Hence it is completely monotonic and logarithmically completely monotonic in $s\in(0,\infty)$, and the ratio $\frac{T_{k,m+1}}{T_{k,m}}$ is strictly increasing on $(0,\infty)$.
\end{theorem}

\begin{proof}
By~\eqref{eq:Tshift}, with $s=x^{-2}$, we have
\[
\frac{T_{k,m+1}(x)}{T_{k,m}(x)}=\frac{x^2}{\mu_{k,m,1}}\biggl[\frac{1}{T_{k,m}(x)}-1\biggr]=\frac{1}{\mu_{k,m,1}}\frac{1}{s}\biggl[\frac{1}{\Phi_{k,m}(s)}-1\biggr].
\]
By Theorem~\ref{thm:stieltjes}, the function $\frac{1}{\Phi_{k,m}}$ is a complete Bernstein function whose constant term in~\eqref{CBF-rep} is $\frac{1}{\Phi_{k,m}(0^+)}=1$. Hence
\[
\frac{1}{s}\biggl[\frac{1}{\Phi_{k,m}(s)}-1\biggr]=\beta+\int_{(0,\infty)}\frac{\td\tau(\lambda)}{s+\lambda}
\]
for some $\beta\ge0$ and some positive measure $\tau$, and this is a Stieltjes function. Its complete and logarithmically complete monotonicity follow from Lemma~\ref{lem:stieltjes}\eqref{st1}. Since $\sigma_{k,m}$ is not a point mass, Lemma~\ref{lem:cs} shows that this function is strictly decreasing in $s$, that is, the ratio $\frac{T_{k,m+1}}{T_{k,m}}$ is strictly increasing in $x$.
\end{proof}

\begin{remark}
Theorem~\ref{thm:ratio} is the analogue for $T_{k,m}$ of Proposition~\ref{prop:hm}\eqref{h4}. In both cases, the mechanism is the same: an exact shift law, followed by the fact that the reciprocal of a Stieltjes function is a complete Bernstein function. The identities~\eqref{eq:hshift} and~\eqref{eq:Tshift} are two-step versions of the exact normalization law of Abu-Ghuwaleh~\cite{AG}; see also~\cite[Section~12.6]{Qi-chapter}. Two steps are needed because the coefficients of $u^{2n+k+1}$ in the expansions of Remark~\ref{rem:qi} vanish.
\end{remark}

\section{\texorpdfstring{Asymptotic behaviour at $\infty$ and at $0^+$}{Asymptotic behaviour at infinity and at zero}}

In this section, we determine the asymptotic behaviour of $T_{k,m}$ at both ends of $(0,\infty)$. For $\ell\in\N_0$, let
\begin{equation*}
\mu_{k,m,\ell}=(a)_{2\ell}\nu_{m,\ell}=(-1)^\ell\frac{(2m+2)!\,(2m+k+2\ell+1)!}{(2m+2\ell+2)!\,(2m+k+1)!}\frac{B_{2m+2\ell+2}}{B_{2m+2}}>0.
\end{equation*}
For $\ell=1$, this agrees with~\eqref{eq:mu1}.

\begin{theorem}\label{thm:infty}
Let $k\in\{-1,0\}\cup\N$ and $m\in\N_0$. For $n\in\N$ and $x>0$, there exists $\theta_n(x)\in(0,1)$ such that
\[
T_{k,m}(x)=\sum_{\ell=0}^{n-1}(-1)^\ell\frac{\mu_{k,m,\ell}}{x^{2\ell}}+(-1)^n\theta_n(x)\frac{\mu_{k,m,n}}{x^{2n}}.
\]
That is, the asymptotic series $\sum_{\ell=0}^\infty(-1)^\ell\mu_{k,m,\ell}x^{-2\ell}$ is enveloping for $T_{k,m}(x)$. This series diverges for every $x>0$. Moreover, we have
\[
\mu_{k,m,\ell}=\int_{(0,\infty)}\frac{\td\sigma_{k,m}(\lambda)}{\lambda^{\ell+1}},\quad \ell\in\N_0,
\]
and this Stieltjes moment sequence is determinate.
\end{theorem}

\begin{proof}
Put $t=\frac{G_a}{x}$ in~\eqref{eq:henv}, take expectations, and use $\E\bigl[G_a^{2\ell}\bigr]=(a)_{2\ell}$. Since $\zeta(2m+2)\le\zeta(2)$, we have
\[
\mu_{k,m,\ell}\ge\frac{(a)_{2\ell}}{\zeta(2)(2\pi)^{2\ell}},
\]
so the series diverges. By Theorem~\ref{thm:stieltjes}, we have
\[
\int_{(0,\infty)}\frac{\td\sigma_{k,m}(\lambda)}{\lambda^{\ell+1}}=\sum_{j=1}^\infty\frac{p_{m,j}}{\omega_j^{2\ell}}\E\bigl[G_a^{2\ell}\bigr]=\nu_{m,\ell}(a)_{2\ell}=\mu_{k,m,\ell}.
\]
Finally, since $\mu_{k,m,\ell}^{1/(2\ell)}=O(\ell)$ as $\ell\to\infty$, so Carleman's condition $\sum_{\ell=1}^\infty\mu_{k,m,\ell}^{-1/(2\ell)}=\infty$ holds, and the moment sequence is determinate.
\end{proof}

\begin{theorem}\label{thm:zero}
Let $k\in\{-1,0\}\cup\N$ and $m\in\N_0$, and let $a=2m+k+2$. As $x\to0^+$, the following statements hold.
\begin{enumerate}
\item\label{z1}
If $m\in\N$, then
\[
\frac{T_{k,m}(x)}{x^2}\to\frac{C_m}{(a-1)(a-2)}=-\frac{(2m+2)(2m+1)B_{2m}}{(2m+k+1)(2m+k)B_{2m+2}}.
\]
\item\label{z2}
If $m=0$ and $k\in\N_0$, then $$\frac{T_{k,0}(x)}{x}\to\frac{6}{k+1}.$$
\item\label{z3}
If $(k,m)=(-1,0)$, then \[T_{-1,0}(x)=6x\ln\frac1x+O(x).\]
\item\label{z4}
We have \[x[\ln T_{k,m}(x)]'\to2\] if $m\in\N$, and \[x[\ln T_{k,m}(x)]'\to1\] if $m=0$.
\end{enumerate}
Moreover, \[x[\ln T_{k,m}(x)]'\to0,\quad x\to\infty.\]
\end{theorem}

\begin{proof}
(1) We have
\[
\frac{T_{k,m}(x)}{x^2}=\E\biggl[\chi\biggl(\frac{G_a}{x}\biggr)G_a^{-2}\biggr]
\]
with $\chi(t)=t^2h_m(t)$, which increases to $C_m$ by Proposition~\ref{prop:hm}\eqref{h2}. Since $a\ge3$, we have $\E\bigl[G_a^{-2}\bigr]=\frac{1}{(a-1)(a-2)}$, and monotone convergence gives the claim.
\par
(2) Similarly, \[\frac{T_{k,0}(x)}{x}=\E\biggl[\chi_0\biggl(\frac{G_a}{x}\biggr)G_a^{-1}\biggr]\] with $\chi_0(t)=th_0(t)\in(0,6)$ tending to $6$ by~\eqref{eq:h0}, and $\E\bigl[G_a^{-1}\bigr]=\frac{1}{k+1}$ since $a=k+2\ge2$. Apply dominated convergence.
\par
(3) By~\eqref{eq:h0}, the function $\epsilon(t)=h_0(t)-\frac{6}{1+t}$ is bounded and $O(t^{-2})$ as $t\to\infty$, so it is integrable on $(0,\infty)$. Since $a=1$, we have
\[
T_{-1,0}(x)=x\int_0^\infty h_0(t)\te^{-xt}\td t=6x\te^x\int_x^\infty\frac{\te^{-u}}{u}\td u+O(x)=6x\ln\frac1x+O(x).
\]
\par
(4) Write $T=T_{k,m}$. By Lemma~\ref{lem:derivs} below, we have
\[
T'(x)=\frac{x^{a-1}}{\Gamma(a)}\int_0^\infty t^{a-2}M_m(t)\te^{-xt}\td t.
\]
If $m\in\N$, then $a\ge3$ and \[tM_m(t)\to2C_m,\quad t\to\infty,\] 
so the Abelian theorem for the Laplace transform~\cite[Chapter~V, Theorem~1]{Widder} gives \[\int_0^\infty t^{a-3}[tM_m(t)]\te^{-xt}\td t\sim2C_m\Gamma(a-2)x^{2-a}.\] Hence \[T'(x)\sim\frac{2C_mx}{(a-1)(a-2)},\] and Item~\eqref{z1} gives $\frac{xT'}{T}\to2$. If $m=0$ and $k\in\N_0$, then $M_0(t)\to6$ by Proposition~\ref{prop:hm}\eqref{h7}, so \[T'(x)\to\frac{6\Gamma(a-1)}{\Gamma(a)}=\frac{6}{k+1},\] and Item~\eqref{z2} gives $\frac{xT'}{T}\to1$. If $(k,m)=(-1,0)$, then \[T'(x)=\int_0^\infty t^{-1}M_0(t)\te^{-xt}\td t\sim6\ln\frac1x,\] because $M_0(t)=O(t^3)$ as $t\to0$, and Item~\eqref{z3} gives $\frac{xT'}{T}\to1$.
\par
For the limit at $\infty$, put $s=x^{-2}$. Then \[x[\ln T_{k,m}(x)]'=-2s\frac{\Phi_{k,m}'(s)}{\Phi_{k,m}(s)}\] and
\[
-s\Phi_{k,m}'(s)=\int_{(0,\infty)}\frac{s}{(s+\lambda)^2}\td\sigma_{k,m}(\lambda)\to0
\]
as $s\to0^+$ by dominated convergence, because \[\frac{s}{(s+\lambda)^2}\le\frac{1}{\lambda}\quad \text{and}\quad \int\frac{\td\sigma_{k,m}(\lambda)}{\lambda}=\mu_{k,m,0}=1.\]
The proof is thus complete.
\end{proof}

\begin{corollary}
Let $k\in\{-1,0\}\cup\N$ and $m\in\N_0$, and let $a=2m+k+2$. Then \[\frac{T_{k,m+1}(x)}{T_{k,m}(x)}\to1, \quad x\to\infty.\] As $x\to0^+$, this ratio tends to $0$ if $m=0$, and to
\[
\frac{[\zeta(2m+2)]^2}{\zeta(2m)\zeta(2m+4)}\frac{(a-1)(a-2)}{a(a+1)}\in(0,1)
\]
if $m\in\N$. For example, the limit is $\frac{7}{60}$ for $(k,m)=(-1,1)$.
\end{corollary}

\begin{proof}
This follows from the identity \[\frac{T_{k,m+1}}{T_{k,m}}=\frac{x^2}{\mu_{k,m,1}}\biggl(\frac{1}{T_{k,m}}-1\biggr),\] from Theorems~\ref{thm:basic} and~\ref{thm:zero}, and from~\eqref{Cm:eq} and~\eqref{eq:mu1}. The limit lies in $(0,1)$ by Theorem~\ref{thm:ratio}.
\end{proof}

\section{\texorpdfstring{Ratios in $k$ and logarithmic concavity}{Ratios in k and logarithmic concavity}}

In this section, we prove Item~\eqref{m4} of Theorem~\ref{main-thm}.

\begin{proposition}\label{prop:elastic}
Let $m\in\N_0$. If the function $\phi_m(t)=\frac{th_m'(t)}{h_m(t)}$ is strictly decreasing on $(0,\infty)$, then $\frac{T_{k+1,m}}{T_{k,m}}$ is strictly increasing on $(0,\infty)$ for every $k\in\{-1,0\}\cup\N$.
\end{proposition}

\begin{proof}
By~\eqref{eq:mixture}, we have
\[
\frac{T_{k+1,m}(x)}{T_{k,m}(x)}=\frac{\int_0^\infty h_m\bigl(\frac{u}{x}\bigr)\gamma_{a+1}(u)\td u}{\int_0^\infty h_m\bigl(\frac{u}{x}\bigr)\gamma_a(u)\td u}.
\]
Here $\frac{\gamma_{a+1}(u)}{\gamma_a(u)}=\frac{u}{a}$ is strictly increasing in $u$, and
\[
\frac{\partial}{\partial x}\ln h_m\biggl(\frac{u}{x}\biggr)=-\frac{1}{x}\phi_m\biggl(\frac{u}{x}\biggr)
\]
is strictly increasing in $u$. Lemma~\ref{lem:rule} gives the claim.
\end{proof}

\begin{theorem}\label{thm:kratio}
Let $k\in\{-1,0\}\cup\N$ and $m\in\N_0$, and let $a=2m+k+2$. Then the ratio $\frac{T_{k+1,m}}{T_{k,m}}$ is strictly increasing on $(0,\infty)$. It increases from $\frac{a-2}{a}$ to $1$ if $m\in\N$, and from $\frac{a-1}{a}$ to $1$ if $m=0$.
\end{theorem}

\begin{proof}
The monotonicity follows from Proposition~\ref{prop:hm}\eqref{h6} and Proposition~\ref{prop:elastic}. The limits follow from Theorem~\ref{thm:klaw} and Theorem~\ref{thm:zero}\eqref{z4}.
\end{proof}

\begin{corollary}\label{cor:order2}
Let $k\in\{-1,0\}\cup\N$ and $m\in\N_0$. Then $x[\ln T_{k,m}(x)]'$ is strictly decreasing on $(0,\infty)$, from $2$ \textup{(}if $m\in\N$\textup{)} or $1$ \textup{(}if $m=0$\textup{)} to $0$. Consequently, $[\ln T_{k,m}]''<0$ on $(0,\infty)$, that is, $T_{k,m}$ is strictly logarithmically concave on $(0,\infty)$, and
\[
(-1)^n[-\ln T_{k,m}(x)]^{(n)}>0,\quad n\in\{0,1,2\},\quad x>0.
\]
\end{corollary}

\begin{proof}
By Theorem~\ref{thm:klaw}, we have \[\frac{T_{k+1,m}}{T_{k,m}}=1-\frac{x(\ln T_{k,m})'}{a},\] which is strictly increasing by Theorem~\ref{thm:kratio}. Hence \[[x(\ln T_{k,m})']'=(\ln T_{k,m})'+x(\ln T_{k,m})''\le0,\] with equality at most at isolated points, and so \[(\ln T_{k,m})''\le-\frac{(\ln T_{k,m})'}{x}<0\] by Theorem~\ref{thm:basic}\eqref{b2}. The limits come from Theorem~\ref{thm:zero}. The cases $n=0$ and $n=1$ follow from $0<T_{k,m}<1$ and $T_{k,m}'>0$.
\end{proof}

\section{Convexity, concavity, and inflection points}

In this section, we prove Item~\eqref{m5} of Theorem~\ref{main-thm}. We start with two derivative formulas.

\begin{lemma}\label{lem:derivs}
Let $k\in\{-1,0\}\cup\N$ and $m\in\N_0$, let $a=2m+k+2$, and let $M_m(t)=-t^2h_m'(t)$. For $x>0$, we have
\begin{align}
T_{k,m}'(x)&=\frac{x^{a-1}}{\Gamma(a)}\int_0^\infty t^{a-2}M_m(t)\te^{-xt}\td t\label{eq:T1}\intertext{and}
T_{k,m}''(x)&=-\frac{x^{a-2}}{\Gamma(a)}\int_0^\infty t^{a-1}M_m'(t)\te^{-xt}\td t.\label{eq:T2}
\end{align}
Moreover, with \[g(t)=t^{a}[-h_m'(t)]=t^{a-2}M_m(t),\] we have
\begin{equation}\label{eq:T1b}
T_{k,m}'(x)=\frac{1}{\Gamma(a)}\int_0^\infty g^{(a-1)}(t)\te^{-xt}\td t.
\end{equation}
\end{lemma}

\begin{proof}
By Theorem~\ref{thm:mixture}, we have \[T_{k,m}(x)=\frac{x^a}{\Gamma(a)}L(x),\] where
\[
L(x)=\int_0^\infty t^{a-1}h_m(t)\te^{-xt}\td t.
\]
Then
\[
T_{k,m}'(x)=\frac{x^{a-1}}{\Gamma(a)}[aL(x)+xL'(x)].
\]
Integrating by parts, and using that $t^ah_m(t)\te^{-xt}$ vanishes at $0$ and at $\infty$, we obtain
\[
xL'(x)=-\int_0^\infty t^ah_m(t)x\te^{-xt}\td t=-\int_0^\infty\bigl[t^ah_m(t)\bigr]'\te^{-xt}\td t.
\]
Hence \[aL+xL'=\int_0^\infty t^a[-h_m'(t)]\te^{-xt}\td t,\] which is~\eqref{eq:T1}.
\par
Differentiating~\eqref{eq:T1} and integrating by parts once more, with $tg(t)\te^{-xt}$ vanishing at both ends, we obtain
\[
T_{k,m}''(x)=\frac{x^{a-2}}{\Gamma(a)}\int_0^\infty[(a-2)g(t)-tg'(t)]\te^{-xt}\td t.
\]
Since $(a-2)g-tg'=-t^{a-1}M_m'$, this is~\eqref{eq:T2}.
\par
Finally, $g(t)=O(t^{a+1})$ as $t\to0$, so $g^{(i)}(0)=0$ for $0\le i\le a-1$. Moreover, $g$ and its derivatives grow at most polynomially. Integrating by parts $a-1$ times gives
\[
x^{a-1}\int_0^\infty g(t)\te^{-xt}\td t=\int_0^\infty g^{(a-1)}(t)\te^{-xt}\td t,
\]
which is~\eqref{eq:T1b}.
\end{proof}

\begin{proposition}\label{prop:convex}
Let $k\in\{-1,0\}\cup\N$ and $m\in\N_0$.
\begin{enumerate}
\item
The function $T_{k,m}$ is not convex on $(0,\infty)$.
\item
If $m\in\N$, then $T_{k,m}$ is not concave on $(0,\infty)$. Consequently, $T_{k,m}$ is not a Bernstein function, and $1-T_{k,m}$ is not completely monotonic on $(0,\infty)$.
\end{enumerate}
\end{proposition}

\begin{proof}
(1) A convex function that is strictly increasing somewhere is unbounded above, whereas $0<T_{k,m}<1$.
\par
(2) If $T=T_{k,m}$ were concave, then, since $T(0^+)=0$, the function $\frac{T(x)}{x}$ would be nonincreasing on $(0,\infty)$. But $\frac{T(x)}{x}\to0$ as $x\to0^+$ by Theorem~\ref{thm:zero}\eqref{z1}, while $T(1)>0$. Since Bernstein functions are concave, the remaining assertions follow.
\end{proof}

\begin{theorem}\label{thm:concave}
For every $k\in\{-1,0\}\cup\N$, the function $T_{k,0}$ is strictly concave on $(0,\infty)$.
\end{theorem}

\begin{proof}
By Proposition~\ref{prop:hm}\eqref{h7}, we have $M_0'\ge0$, and $M_0'$ is not identically zero. Insert this into~\eqref{eq:T2}.
\end{proof}

\begin{theorem}\label{thm:inflection}
Let $k\in\{-1,0\}\cup\N$ and $m\in\N$. Then there exists $x_{k,m}>0$ such that $T_{k,m}$ is strictly convex on $(0,x_{k,m}]$ and strictly concave on $[x_{k,m},\infty)$. In particular, $T_{k,m}$ has exactly one inflection point on $(0,\infty)$.
\end{theorem}

\begin{proof}
Let $a=2m+k+2\ge3$. By Proposition~\ref{prop:hm}\eqref{h7}, the function $M_m$ is strictly geometrically concave and tends to $0$ at both ends of $(0,\infty)$. Hence $z\mapsto\ln M_m(\te^z)$ is strictly concave on $\R$ and tends to $-\infty$ at both ends, so it has exactly one critical point. Consequently, there exists $t_m>0$ such that $M_m'>0$ on $(0,t_m)$ and $M_m'<0$ on $(t_m,\infty)$.
\par
By~\eqref{eq:T2}, the function $-\frac{\Gamma(a)}{x^{a-2}}T_{k,m}''(x)$ is the Laplace transform of $t^{a-1}M_m'(t)$, which changes sign exactly once on $(0,\infty)$. Since the Laplace kernel is strictly totally positive, the variation-diminishing property~\cite[Chapter~3]{Karlin} shows that $T_{k,m}''$ has at most one sign change on $(0,\infty)$.
\par
As $x\to\infty$, Watson's lemma and \[M_m'(t)=6\nu_{m,1}t^2+O(t^4),\quad t\to0\] give
\[
\int_0^\infty t^{a-1}M_m'(t)\te^{-xt}\td t\sim\frac{6\nu_{m,1}\Gamma(a+2)}{x^{a+2}}>0,
\]
so $T_{k,m}''<0$ for large $x$. As $x\to0^+$, integration by parts gives
\begin{multline*}
\int_0^\infty t^{a-1}M_m'(t)\te^{-xt}\td t\\
=-(a-1)\int_0^\infty t^{a-3}[tM_m(t)]\te^{-xt}\td t+x\int_0^\infty t^{a-2}[tM_m(t)]\te^{-xt}\td t.
\end{multline*}
Since $tM_m(t)\to2C_m$ as $t\to\infty$, the Abelian theorem~\cite[Chapter~V, Theorem~1]{Widder} shows that the right-hand side is asymptotic to
\[
2C_m\bigl[-(a-1)\Gamma(a-2)+\Gamma(a-1)\bigr]x^{2-a}=-2C_m\Gamma(a-2)x^{2-a}<0,
\]
so $T_{k,m}''>0$ for small $x$. Hence $T_{k,m}''$ changes sign exactly once, from positive to negative, at some point $x_{k,m}$. The proof is complete.
\end{proof}

\section{\texorpdfstring{The Bernstein property and complete monotonicity of $-\ln T_{k,0}$}{The Bernstein property and complete monotonicity of -ln T\_\{k,0\}}}

In this section, we prove Item~\eqref{m6} of Theorem~\ref{main-thm}.

\begin{corollary}\label{cor:bcrit}
Let $k\in\{-1,0\}\cup\N$ and $m\in\N_0$, and let $a=2m+k+2$. Then $T_{k,m}$ is a Bernstein function, equivalently $1-T_{k,m}$ is completely monotonic on $(0,\infty)$, if and only if
\[
\frac{\td^{\,a-1}}{\td t^{a-1}}\bigl\{t^{a}[-h_m'(t)]\bigr\}\ge0,\quad t>0.
\]
\end{corollary}

\begin{proof}
If the derivative is nonnegative, then $T_{k,m}'$ is completely monotonic by~\eqref{eq:T1b} and~\eqref{eq:bernstein}, and $T_{k,m}>0$. Conversely, if $T_{k,m}'$ is completely monotonic, then \[T_{k,m}'(x)=\int_{[0,\infty)}\te^{-xt}\td\mu(t)\] for a positive measure $\mu$. By~\eqref{eq:T1b} and the uniqueness of the Laplace transform, we have $\td\mu(t)=\frac{g^{(a-1)}(t)}{\Gamma(a)}\td t$, so $g^{(a-1)}\ge0$ almost everywhere, hence everywhere by continuity.
\end{proof}

\begin{lemma}\label{lem:cusa}
For $w>0$, we have the Cusa-type inequality
\[
w\cosh w+2w>3\sinh w,
\]
that is, 
\[
\frac{\sinh w}{w}<\frac{2+\cosh w}{3}.\]
Consequently, the function $t\mapsto t^3[-h_0'(t)]$ is strictly convex on $(0,\infty)$.
\end{lemma}

\begin{proof}
For $n\in\N$, the coefficient of $w^{2n+1}$ in the Maclaurin series of the function $w\cosh w+2w-3\sinh w$ is
\[
\frac{1}{(2n)!}-\frac{3}{(2n+1)!}=\frac{2n-2}{(2n+1)!},
\]
and the coefficient of $w$ is $1+2-3=0$. Hence
\[
w\cosh w+2w-3\sinh w=\sum_{n=2}^\infty\frac{2n-2}{(2n+1)!}w^{2n+1}=\frac{w^5}{60}+\dotsb>0.
\]
\par
Put $u=\frac{t}{2}$. By~\eqref{eq:hm}, we have $h_0(t)=\frac{3(u\coth u-1)}{u^2}$, and a direct computation gives
\[
t^3[-h_0'(t)]=12B(u),\quad B(u)=u\coth u+\frac{u^2}{\sinh^2u}-2.
\]
Differentiating twice, we obtain
\[
B''(u)=\frac{u}{\sinh^4u}\bigl(w\cosh w+2w-3\sinh w\bigr)\Big|_{w=2u}>0.
\]
Since $t=2u$, convexity in $t$ and in $u$ are equivalent.
\end{proof}

\begin{proposition}\label{prop:hurwitz}
For $k\in\N$ and $x>0$, we have
\[
T_{k,0}(x)=\frac{6x}{k+1}-\frac{12x^2}{k(k+1)}+\frac{12}{k+1}x^{k+2}\zeta(k+1,x+1),
\]
where \[\zeta(s,q)=\sum_{n=0}^\infty\frac{1}{(n+q)^s}\] denotes the Hurwitz zeta function.
\end{proposition}

\begin{proof}
Insert~\eqref{eq:h0} into~\eqref{eq:mixture} with $a=k+2\ge3$, and use
\[
\int_0^\infty\frac{t^{s-1}\te^{-xt}}{\te^t-1}\td t=\Gamma(s)\zeta(s,x+1),\quad s>1;
\]
see~\cite[Section~23.2]{abram}.
\end{proof}

\begin{theorem}\label{thm:bernstein}
Let $k\in\{-1,0\}\cup\N$. The function $1-T_{k,0}$ is completely monotonic on $(0,\infty)$, that is, $T_{k,0}$ is a Bernstein function, if and only if $k\in\{-1,0,1\}$.
\end{theorem}

\begin{proof}
We use Corollary~\ref{cor:bcrit} with $a=k+2$ and $g(t)=t^{a}[-h_0'(t)]$.
\begin{itemize}
\item
For $k=-1$, we have $a-1=0$ and $g(t)=t[-h_0'(t)]>0$ by Proposition~\ref{prop:hm}\eqref{h2}.
\item
For $k=0$, we have $g'=M_0'\ge0$ by Proposition~\ref{prop:hm}\eqref{h7}.
\item
For $k=1$, we have $g''=\bigl\{t^3[-h_0'(t)]\bigr\}''>0$ by Lemma~\ref{lem:cusa}.
\end{itemize}
\par
Now let $k\ge2$. If $1-T_{k,0}$ were completely monotonic, then $T_{k,0}^{(4)}\le0$ on $(0,\infty)$. By Proposition~\ref{prop:hurwitz}, we have
\[
T_{k,0}^{(4)}(x)=\frac{12}{k+1}\bigl[x^{k+2}\zeta(k+1,x+1)\bigr]^{(4)}.
\]
Since $\zeta(k+1,x+1)$ is analytic for $|x|<1$ with value $\zeta(k+1)>0$ at $x=0$, we have
\[
\bigl[x^{k+2}\zeta(k+1,x+1)\bigr]^{(4)}=\frac{(k+2)!}{(k-2)!}\zeta(k+1)x^{k-2}[1+O(x)]>0,\quad x\to0^+,
\]
a contradiction.
\end{proof}

\begin{theorem}\label{thm:mainm0}
Let $k\in\{-1,0,1\}$. Then $-\ln T_{k,0}$ is completely monotonic on $(0,\infty)$; equivalently, $\frac{1}{T_{k,0}}$ is logarithmically completely monotonic on $(0,\infty)$. Moreover, $T_{k,0}^\alpha$ is a Bernstein function for every $\alpha\in(0,1]$.
\end{theorem}

\begin{proof}
By Theorem~\ref{thm:bernstein}, the function $T=T_{k,0}$ is a positive Bernstein function, so $T'$ is completely monotonic. Since $y\mapsto\frac1y$ is completely monotonic on $(0,\infty)$, the composition $\frac1T$ is completely monotonic~\cite[Chapter~3]{SSV}. Hence $(\ln T)'=\frac{T'}T$ is completely monotonic as a product of completely monotonic functions, that is, $(-1)^n(-\ln T)^{(n)}\ge0$ for $n\in\N$. For $n=0$, we have $-\ln T>0$ because $T<1$. Finally, $y\mapsto y^\alpha$ is a Bernstein function for $\alpha\in(0,1]$, and compositions of Bernstein functions are Bernstein functions~\cite[Chapter~3]{SSV}.
\end{proof}

\begin{remark}
Since $c_{-1,1}=\frac{1}{12}$, we have \[T_{-1,0}(x)=12xR_{-1,0}(x),\] where
\[
R_{-1,0}(x)=\ln\Gamma(x)-\biggl(x-\frac12\biggr)\ln x+x-\frac12\ln(2\pi)
\]
is Binet's function. By Theorems~\ref{thm:bernstein} and~\ref{thm:mainm0}, the function $xR_{-1,0}(x)$ is a Bernstein function, and its reciprocal is logarithmically completely monotonic on $(0,\infty)$. The same holds for
\[
T_{0,0}(x)=12x^2\biggl[\ln x-\psi(x)-\frac{1}{2x}\biggr]\quad\text{and}\quad T_{1,0}(x)=6x^3\biggl[\psi'(x)-\frac1x-\frac{1}{2x^2}\biggr].
\]
For $k\ge2$ or $m\in\N$, the function $T_{k,m}$ is not a Bernstein function, by Theorem~\ref{thm:bernstein} and Proposition~\ref{prop:convex}, so the argument of Theorem~\ref{thm:mainm0} does not apply.
\end{remark}

\section{\texorpdfstring{The logarithm of $T_{k,m}$}{The logarithm of T\_\{k,m\}}}

In this section, we prove Item~\eqref{m7} of Theorem~\ref{main-thm}. In contrast with $\ln h_m$, which has a Maclaurin series with radius of convergence $2\pi$ and coefficients of alternating sign~\cite[Theorem~5.2]{QiB}, the function $\ln T_{k,m}$ has no convergent expansion at either end of $(0,\infty)$.

\begin{proposition}\label{prop:lnT}
Let $k\in\{-1,0\}\cup\N$ and $m\in\N_0$.
\begin{enumerate}
\item
We have $\ln T_{k,m}(x)\to-\infty$ as $x\to0^+$, so $\ln T_{k,m}$ has no power-series expansion at $x=0$.
\item
As $x\to\infty$, we have
\[
\ln T_{k,m}(x)\sim\sum_{\ell=1}^\infty\frac{d_{k,m,\ell}}{x^{2\ell}},
\]
where the coefficients are determined recursively by
\begin{equation}\label{eq:logrec}
d_{k,m,n}=(-1)^n\mu_{k,m,n}-\frac{1}{n}\sum_{i=1}^{n-1}(-1)^{n-i}i\,d_{k,m,i}\,\mu_{k,m,n-i},\quad n\in\N.
\end{equation}
In particular, $d_{k,m,1}=-\mu_{k,m,1}$. The series $\sum_{\ell=1}^\infty d_{k,m,\ell}z^\ell$ has radius of convergence $0$.
\end{enumerate}
\end{proposition}

\begin{proof}
(1) This follows from Theorem~\ref{thm:basic}\eqref{b1}.
\par
(2) Compose the asymptotic expansion in Theorem~\ref{thm:infty} with $\ln(1+u)$. With \[C(z)=\sum_{\ell=0}^\infty(-1)^\ell\mu_{k,m,\ell}z^\ell \quad\text{and}\quad D(z)=\sum_{\ell=1}^\infty d_{k,m,\ell}z^\ell,\] the recurrence~\eqref{eq:logrec} follows by comparing coefficients in $zC(z)D'(z)=zC'(z)$. If $\sum_{\ell=1}^\infty d_{k,m,\ell}z^\ell$ converged for some $z\ne0$, then so would $C=\exp D$, contradicting Theorem~\ref{thm:infty}.
\end{proof}

\begin{table}[ht]
\centering
\caption{Coefficients $d_{k,m,\ell}$ of $\ln T_{k,m}(x)\sim\sum_{\ell=1}^\infty d_{k,m,\ell}x^{-2\ell}$, computed from~\eqref{eq:logrec}.}\label{tab:d}
\renewcommand{\arraystretch}{2.1}
\begin{tabular}{@{}lllll@{}}
\toprule
$(k,m)$ & $d_{k,m,1}$ & $d_{k,m,2}$ & $d_{k,m,3}$ & $d_{k,m,4}$\\
\midrule
$(-1,0)$ & $\displaystyle-\frac{1}{30}$ & $\displaystyle\frac{113}{12600}$ & $\displaystyle-\frac{3877}{567000}$ & $\displaystyle\frac{17162941}{1746360000}$\\
$(-1,1)$ & $\displaystyle-\frac{2}{7}$ & $\displaystyle\frac{17}{98}$ & $\displaystyle-\frac{2825}{11319}$ & $\displaystyle\frac{4916099}{8240232}$\\
$(0,1)$ & $\displaystyle-\frac{10}{21}$ & $\displaystyle\frac{341}{882}$ & $\displaystyle-\frac{216065}{305613}$ & $\displaystyle\frac{461382905}{222486264}$\\
$(1,1)$ & $\displaystyle-\frac{5}{7}$ & $\displaystyle\frac{73}{98}$ & $\displaystyle-\frac{19015}{11319}$ & $\displaystyle\frac{8123711}{1373372}$\\
\bottomrule
\end{tabular}
\end{table}

\begin{lemma}\label{lem:rN}
For $N\in\N_0$ and $u>-1$, we have
\[
\frac{1}{(1+u)^2}=\sum_{n=0}^{N-1}(n+1)(-u)^n+(-u)^N\varrho_N(u),\quad \varrho_N(u)=\frac{(N+1)+Nu}{(1+u)^2}.
\]
On $[0,\infty)$, the function $\varrho_N$ is positive and strictly decreasing, with $\varrho_N(0)=N+1$.
\end{lemma}

\begin{proof}
Use the identity
\[
\sum_{n=0}^{N-1}(n+1)y^n=\frac{1-(N+1)y^N+Ny^{N+1}}{(1-y)^2}
\]
with $y=-u$. Moreover, \[\varrho_N'(u)=-\frac{N+2+Nu}{(1+u)^3}<0.\qedhere\]
\end{proof}

\begin{theorem}\label{thm:dsigns}
Let $k\in\{-1,0\}\cup\N$ and $m\in\N_0$, and let $\eta=\eta_{k,m}\colon(0,\infty)\to[0,1]$ be the function associated with the Stieltjes function $\Phi_{k,m}$ by Lemma~\ref{lem:stieltjes}\eqref{st3}. Then
\[
\kappa_n=\int_0^\infty\frac{\eta(\lambda)}{\lambda^{n+2}}\td\lambda<\infty,\quad n\in\N_0,
\]
and the coefficients in Proposition~\ref{prop:lnT} are
\[
d_{k,m,\ell}=(-1)^\ell\kappa_{\ell-1}=(-1)^\ell\int_0^\infty\frac{\eta(\lambda)}{\lambda^{\ell+1}}\td\lambda,\quad \ell\in\N.
\]
In particular, $(-1)^\ell d_{k,m,\ell}>0$ for $\ell\in\N$. Moreover, $(|d_{k,m,\ell}|)_{\ell\in\N}$ is a Stieltjes moment sequence, hence logarithmically convex:
\[
d_{k,m,\ell}^2\le d_{k,m,\ell-1}d_{k,m,\ell+1},\quad \ell\ge2.
\]
\end{theorem}

\begin{proof}
Write \[\Phi=\Phi_{k,m}=\int_{(0,\infty)}\frac{\td\sigma(\lambda)}{s+\lambda} \quad\text{and}\quad \mu_\ell=\mu_{k,m,\ell}=\int_{(0,\infty)}\frac{\td\sigma(\lambda)}{\lambda^{\ell+1}},\] as in Theorems~\ref{thm:stieltjes} and~\ref{thm:infty}.
\par
\emph{Step 1: the asymptotic expansion of $-\frac{\Phi'}{\Phi}$.} By Lemma~\ref{lem:rN} with $u=\frac{s}{\lambda}$, we have
\[
-\Phi'(s)=\int_{(0,\infty)}\frac{\td\sigma(\lambda)}{(s+\lambda)^2}=\sum_{n=0}^{N-1}(n+1)(-s)^n\mu_{n+1}+(-s)^N\int_{(0,\infty)}\frac{\varrho_N(s/\lambda)}{\lambda^{N+2}}\td\sigma(\lambda),
\]
and the last integral lies in $[0,(N+1)\mu_{N+1}]$. So $-\Phi'$ has the asymptotic expansion obtained by differentiating \[C(s)=\sum_{\ell=0}^\infty(-1)^\ell\mu_\ell s^\ell\] termwise. Since $\Phi(0^+)=1$, the function $g=-\frac{\Phi'}{\Phi}=-(\ln\Phi)'$ has the asymptotic expansion
\[
g(s)\sim-\sum_{\ell=1}^\infty\ell d_{k,m,\ell}s^{\ell-1}=\sum_{n=0}^\infty g_ns^n,\quad g_n=-(n+1)d_{k,m,n+1},
\]
as $s\to0^+$, by Proposition~\ref{prop:lnT}.
\par
\emph{Step 2: the moments of $\eta$.} By Lemma~\ref{lem:stieltjes}\eqref{st3}, we have \[g(s)=\int_0^\infty\frac{\eta(\lambda)}{(s+\lambda)^2}\td\lambda.\] Suppose that $\kappa_n<\infty$ and $g_n=(-1)^n(n+1)\kappa_n$ for all $n<N$. Lemma~\ref{lem:rN} gives
\[
\frac{(-1)^N}{s^N}\Biggl[g(s)-\sum_{n=0}^{N-1}g_ns^n\Biggr]=\int_0^\infty\frac{\eta(\lambda)}{\lambda^{N+2}}\varrho_N\biggl(\frac{s}{\lambda}\biggr)\td\lambda.
\]
As $s\to0^+$, the left-hand side tends to $(-1)^Ng_N$. On the right-hand side, $\varrho_N\bigl(\frac{s}{\lambda}\bigr)$ increases to $N+1$, so the right-hand side tends to $(N+1)\kappa_N$ by monotone convergence. Hence $\kappa_N<\infty$ and $g_N=(-1)^N(N+1)\kappa_N$. By induction, this holds for every $N\in\N_0$.
\par
\emph{Conclusion.} Comparing Steps~1 and~2 gives \[d_{k,m,n+1}=(-1)^{n+1}\kappa_n.\] Each $\kappa_n$ is positive, since $\eta=0$ almost everywhere would force $\Phi$ to be constant. Finally, with $\tau=\frac{1}{\lambda}$, we have \[\kappa_{\ell-1}=\int_0^\infty\tau^{\ell-1}\eta\biggl(\frac1\tau\biggr)\td\tau,\] so $(\kappa_{\ell-1})_{\ell\in\N}$ is a Stieltjes moment sequence, and its logarithmic convexity follows from the Cauchy--Schwarz inequality.
\end{proof}

\section{Completely monotonic degrees}\label{sec:degree}

In this section, we prove Item~\eqref{m8} of Theorem~\ref{main-thm}. By Theorem~\ref{thm:laplace}, the function $(-1)^mR_{k,m}$ is completely monotonic on $(0,\infty)$, and it tends to $0$ at $\infty$. Throughout this section, we write
\[
D_{k,m}=\deg_{\mathrm{cm}}^x\bigl[(-1)^mR_{k,m}(x)\bigr].
\]
Since $c_{k,m+1}$ has the sign $(-1)^m$, the definition~\eqref{eq:T} gives
\begin{equation}\label{eq:RT}
(-1)^mR_{k,m}(x)=\frac{|c_{k,m+1}|}{x^{a}}T_{k,m}(x),\quad x>0.
\end{equation}

\begin{remark}\label{rem:qi-conj}
In~\cite{MahmoudQi, Qi-Liu, XuCen}, the remainders are written as
\[
R_n(t)=(-1)^n\Biggl[\ln\Gamma(t)-\biggl(t-\frac12\biggr)\ln t+t-\frac12\ln(2\pi)-\sum_{k=1}^{n}\frac{B_{2k}}{2k(2k-1)t^{2k-1}}\Biggr],\quad n\in\N_0,
\]
and their derivatives. Since $R_{k+1,m}=-R_{k,m}'$, we have \[R_n=(-1)^nR_{-1,n}\quad \text{and}\quad (-1)^{\ell}R_n^{(\ell)}=(-1)^nR_{\ell-1,n}\] for $\ell\in\N$. In our notation, the conjectures posed in~\cite[Section~4]{Qi-Liu} and modified in~\cite[Section~2]{MahmoudQi} read
\begin{equation}\label{eq:qi-conj}
D_{k,m}=
\begin{dcases}
a-1, & m=0;\\
a-2, & m=1;\\
a-3, & m\ge2,
\end{dcases}
\quad a=2m+k+2.
\end{equation}
The cases $(k,m)\in\{(-1,0),(0,0),(-1,1),(0,1)\}$ were proved in~\cite{MahmoudQi, Qi-Liu, XuCen}, and the cases $(k,m)\in\{(1,0),(1,1)\}$ in~\cite[Theorems~1 and~2]{XuCen}. For $k=0$ and $m\ge2$, it was shown in~\cite{MahmoudQi} that $a-3\le D_{0,m}\le a-2$, and for $(k,m)=(1,2)$, it was shown in~\cite{Qi-ArabJ} that $4\le D_{1,2}\le5$. The lower bound $D_{-1,m}\ge m$ follows from~\cite{KP2009}.
\end{remark}

\subsection{Three lemmas}

\begin{lemma}\label{lem:deg-basic}
Let $f$ be completely monotonic on $(0,\infty)$ with $f(\infty)=0$, and let $I_f$ be the set of $r\in\R$ such that $x^rf(x)$ is completely monotonic on $(0,\infty)$.
\begin{enumerate}
\item\label{db1}
If $r\in I_f$ and $s\le r$, then $s\in I_f$. If $I_f$ is bounded above, then $\sup I_f\in I_f$; that is,
\[
I_f=\bigl(-\infty,\deg_{\mathrm{cm}}^x[f(x)]\bigr].
\]
\item\label{db2}
Let $F$ be a nonconstant completely monotonic function on $(0,\infty)$, and let $n\in\N$. If the limit $F^{(n)}(0^+)$ exists and is finite, then it satisfies $(-1)^nF^{(n)}(0^+)>0$.
\end{enumerate}
\end{lemma}

\begin{proof}
(1) The function $x^{s-r}$ is completely monotonic for $s\le r$, and products of completely monotonic functions are completely monotonic. If $r_n\in I_f$ and $r_n\uparrow r$, then $x^{r_n}f(x)\to x^rf(x)$ pointwise, and pointwise limits of completely monotonic functions are completely monotonic~\cite[Chapter~1]{SSV}.
\par
(2) The function $g=(-1)^nF^{(n)}$ is completely monotonic, so it is nonnegative and nonincreasing. If $g(0^+)=0$, then $g\equiv0$, so $F$ is a polynomial. A nonconstant polynomial cannot be nonnegative and nonincreasing on $(0,\infty)$, a contradiction.
\end{proof}

\begin{lemma}\label{lem:onemode}
Let $N\ge2$ be an integer, and let $g_N(u)=\frac{u^N}{1+u^2}$. Then $g_N^{(N-2)}(u)>0$ for $u>0$.
\end{lemma}

\begin{proof}
Polynomial division gives \[g_N(u)=P_N(u)+(-1)^{\lfloor N/2\rfloor}\varrho(u),\] where $P_N$ is a polynomial of degree $N-2$ with leading coefficient $1$, and where \[\varrho(u)=\frac{1}{1+u^2}=\Im\frac{1}{u-\ti}\] if $N$ is even and \[\varrho(u)=\frac{u}{1+u^2}=\Re\frac{1}{u-\ti}\] if $N$ is odd. With $n=N-2$, we obtain
\[
g_N^{(n)}(u)=n!+(-1)^{\lfloor N/2\rfloor}\varrho^{(n)}(u)
\]
and
\[
\bigl|\varrho^{(n)}(u)\bigr|\le\biggl|\frac{n!}{(u-\ti)^{n+1}}\biggr|=\frac{n!}{(1+u^2)^{(n+1)/2}}<n!
\]
for $u>0$.
\end{proof}

\begin{lemma}\label{lem:R0near0}
For $x\in(0,1)$, we have
\begin{align*}
R_{-1,0}(x)&=-\biggl(x+\frac12\biggr)\ln x+x-\frac12\ln(2\pi)+\ln\Gamma(x+1),\\
R_{0,0}(x)&=\frac{1}{2x}+\ln x-\psi(x+1),\intertext{and}
R_{k,0}(x)&=\frac{k!}{2x^{k+1}}-\frac{(k-1)!}{x^k}+(-1)^{k-1}\psi^{(k)}(x+1),\quad k\in\N.
\end{align*}
In particular, for every $k\in\{-1,0\}\cup\N$, the functions $x^{k+1}R_{k,0}(x)$ and $x^{k+2}R_{k,0}'(x)$ are $O(1+|\ln x|)$ as $x\to0^+$.
\end{lemma}

\begin{proof}
Use
\begin{align*}
\ln\Gamma(x)&=\ln\Gamma(x+1)-\ln x,\\
\psi(x)&=\psi(x+1)-\frac1x, \intertext{and}
\psi^{(k)}(x)&=\psi^{(k)}(x+1)+(-1)^{k-1}\frac{k!}{x^{k+1}}
\end{align*} 
in~\eqref{eq:R-1}, \eqref{eq:R0}, and~\eqref{eq:Rk}, and note that $\ln\Gamma(x+1)$ and $\psi^{(k)}(x+1)$ are analytic for $|x|<1$.
\end{proof}

\subsection{Bounds for the completely monotonic degrees}

\begin{theorem}\label{thm:degree}
Let $k\in\{-1,0\}\cup\N$ and $m\in\N_0$, and let $a=2m+k+2$.
\begin{enumerate}
\item\label{d1}
If $a\ge3$, then $x^{a-3}(-1)^mR_{k,m}(x)$ is completely monotonic on $(0,\infty)$. Hence $D_{k,m}\ge a-3$.
\item\label{d2}
We have $D_{k,0}\le a-1$, and $D_{k,m}\le a-2$ for $m\in\N$.
\item\label{d3}
If $m\ge2$, then $D_{k,m}<a-2$. Consequently, $a-3\le D_{k,m}<a-2$.
\item
If $m=1$ and $k\ge2$, then $a-3\le D_{k,1}<a-2$.
\item
If $m=0$ and $k\ge2$, then $a-3\le D_{k,0}<a-1$, that is, $k-1\le D_{k,0}<k+1$.
\item
If $m=0$ and $k\in\{-1,0,1\}$, then $D_{k,0}=a-1=k+1$.
\end{enumerate}
\end{theorem}

\begin{proof}
(1) Let $\varphi(t)=t^{a-1}h_m(t)$. By~\eqref{eq:RT} and~\eqref{eq:mixture}, we have
\[
(-1)^mR_{k,m}(x)=\frac{|B_{2m+2}|}{(2m+2)!}\int_0^\infty\varphi(t)\te^{-xt}\td t.
\]
Since $\varphi(t)=O(t^{a-1})$ as $t\to0$, we have $\varphi^{(i)}(0)=0$ for $0\le i\le a-2$, and $\varphi$ and its derivatives grow at most polynomially. Integrating by parts $a-3$ times gives
\[
x^{a-3}(-1)^mR_{k,m}(x)=\frac{|B_{2m+2}|}{(2m+2)!}\int_0^\infty\varphi^{(a-3)}(t)\te^{-xt}\td t.
\]
By~\eqref{eq:hclosed}, we have \[\varphi(t)=\sum_{j=1}^\infty p_{m,j}\omega_j^2\frac{t^{a-1}}{t^2+\omega_j^2}\quad\text{and}\quad \frac{t^{a-1}}{t^2+\omega_j^2}=\omega_j^{a-3}g_{a-1}\biggl(\frac{t}{\omega_j}\biggr)\] in the notation of Lemma~\ref{lem:onemode}. Since the series of derivatives converges locally uniformly on $[0,\infty)$, we obtain
\[
\varphi^{(a-3)}(t)=\sum_{j=1}^\infty p_{m,j}\omega_j^2g_{a-1}^{(a-3)}\biggl(\frac{t}{\omega_j}\biggr)>0,\quad t>0,
\]
by Lemma~\ref{lem:onemode}. The claim follows from~\eqref{eq:bernstein}.
\par
(2) Let $m\in\N$ and $r>a-2$, and put $b=a-r<2$. By~\eqref{eq:RT}, we have
\[
\frac{\td}{\td x}\ln\bigl[x^r(-1)^mR_{k,m}(x)\bigr]=\frac{x[\ln T_{k,m}(x)]'-b}{x},
\]
which is positive near $0$ by Theorem~\ref{thm:zero}\eqref{z4}. So $x^r(-1)^mR_{k,m}(x)$ is increasing near $0$, and it is not completely monotonic. For $m=0$, the same argument with $r>a-1$ and $b<1$ applies.
\par
(3) Let $m\ge2$, and let $F(x)=x^{a-2}(-1)^mR_{k,m}(x)$. By~\eqref{eq:R-1}, \eqref{eq:R0}, and~\eqref{eq:Rk}, we have
\[
F(x)=(-1)^m\Biggl[x^{2m+k}R_{k,0}(x)-\sum_{n=1}^mc_{k,n}x^{2(m-n)}\Biggr].
\]
By Lemma~\ref{lem:R0near0}, the derivative of the function
\[
x^{2m+k}R_{k,0}(x)=x^{2m-1} x^{k+1}R_{k,0}(x)
\]
is $O\bigl(x^{2m-2}(1+|\ln x|)\bigr)$, which tends to $0$ as $x\to0^+$ because $m\ge2$. The finite sum is an even polynomial. Hence $F'(0^+)=0$. Since $F(0^+)=|c_{k,m}|>0$ and $F(\infty)=0$, the function $F$ is not constant, and Lemma~\ref{lem:deg-basic}\eqref{db2} shows that $F$ is not completely monotonic. So $a-2$ does not lie in the set $I_f$ for $f=(-1)^mR_{k,m}$, and Lemma~\ref{lem:deg-basic}\eqref{db1} and Item~\eqref{d2} give $D_{k,m}<a-2$. The lower bound is Item~\eqref{d1}.
\par
(4) Let $m=1$ and $k\ge2$, so that $a-2=k+2$. By Lemma~\ref{lem:R0near0}, the function
\begin{multline*}
F(x)=-x^{k+2}R_{k,1}(x)=c_{k,1}-x^{k+2}R_{k,0}(x)\\
=c_{k,1}-\frac{k!}{2}x+(k-1)!x^2-x^{k+2}(-1)^{k-1}\psi^{(k)}(x+1)
\end{multline*}
is analytic for $|x|<1$. Since $k+2\ge4$, its Maclaurin series has no term in $x^3$, that is, $F'''(0)=0$. As in Item~\eqref{d3}, $F$ is not constant, so it is not completely monotonic, and $D_{k,1}<a-2$.
\par
(5) Let $m=0$ and $k\ge2$, so that $a-1=k+1$. By Lemma~\ref{lem:R0near0}, the function
\[
F(x)=x^{k+1}R_{k,0}(x)=\frac{k!}{2}-(k-1)!x+x^{k+1}(-1)^{k-1}\psi^{(k)}(x+1)
\]
is analytic for $|x|<1$ and satisfies $F''(0)=0$, because $k+1\ge3$. As before, $D_{k,0}<a-1$.
\par
(6) Let $k\in\{-1,0,1\}$. By Theorem~\ref{thm:bernstein}, the function $T=T_{k,0}$ is a Bernstein function with $T(0^+)=0$. Hence
\[
\frac{T(x)}{x}=\int_0^1T'(xu)\td u
\]
is completely monotonic on $(0,\infty)$, since $T'$ is. By~\eqref{eq:RT}, we have \[x^{a-1}R_{k,0}(x)=c_{k,1}\frac{T_{k,0}(x)}{x}\] with $c_{k,1}>0$, so $D_{k,0}\ge a-1$. Item~\eqref{d2} gives the reverse inequality.
\end{proof}

\begin{corollary}
In the notation of Remark~\ref{rem:qi-conj}, the following statements hold.
\begin{enumerate}
\item
For every $\ell\ge3$, we have \[\ell-2\le\deg_{\mathrm{cm}}^t\bigl[(-1)^\ell R_0^{(\ell)}(t)\bigr]<\ell\quad \text{and}\quad \ell\le\deg_{\mathrm{cm}}^t\bigl[(-1)^\ell R_1^{(\ell)}(t)\bigr]<\ell+1.\] So the conjectured values $\ell$ and $\ell+1$ in~\eqref{eq:qi-conj} are false for $\ell\ge3$. For instance,
\[
x^3\biggl[-\psi''(x)-\frac{1}{x^2}-\frac{1}{x^3}\biggr]=1-x+2\zeta(3)x^3-6\zeta(4)x^4+\dotsb,\quad x\to0^+,
\]
has vanishing second derivative at $0^+$, so it is not completely monotonic.
\item
For $n\ge2$ and $\ell\in\N_0$, we have
\[
\ell+2n-2\le\deg_{\mathrm{cm}}^t\bigl[(-1)^\ell R_n^{(\ell)}(t)\bigr]<\ell+2n-1.
\]
In particular, \[2n-2\le\deg_{\mathrm{cm}}^t[R_n(t)]<2n-1,\quad 2n-1\le\deg_{\mathrm{cm}}^t[-R_n'(t)]<2n,\] and \[4\le\deg_{\mathrm{cm}}^t\bigl[R_2''(t)\bigr]<5.\] These sharpen the bounds in~\cite{KP2009, MahmoudQi, Qi-ArabJ}.
\end{enumerate}
\end{corollary}

\begin{proof}
Use $(-1)^\ell R_n^{(\ell)}=(-1)^nR_{\ell-1,n}$, so that $(k,m)=(\ell-1,n)$ and $a=2n+\ell+1$, and apply Theorem~\ref{thm:degree}. The expansion in~(1) follows from \[-\psi''(x)=\frac{2}{x^3}-\psi''(x+1)\quad \text{and}\quad \psi''(x+1)=-2\zeta(3)+6\zeta(4)x-\dotsb.\]
The proof is thus complete.
\end{proof}

\begin{remark}
The functions $1-T_{k,0}$ and $-\ln T_{k,0}$ for $k\in\{-1,0,1\}$, which are completely monotonic by Theorems~\ref{thm:bernstein} and~\ref{thm:mainm0}, have completely monotonic degree $0$. Indeed, for $r>0$, both $x^r[1-T_{k,0}(x)]$ and $-x^r\ln T_{k,0}(x)$ tend to $0$ as $x\to0^+$ by Theorem~\ref{thm:zero}, whereas a nonzero completely monotonic function is positive and nonincreasing.
\end{remark}

\subsection{Numerical values}
For $m\ge2$, and for $m=1$ with $k\ge2$, Theorem~\ref{thm:degree} leaves $D_{k,m}$ in the interval $[a-3,a-2)$. The proof of Item~\eqref{d1} gives an exact criterion for the fractional part. Let $\theta\in(0,1)$ and $\varphi(t)=t^{a-1}h_m(t)$. Since $\varphi^{(a-3)}(0)=0$ and \[x^{\theta-1}=\int_0^\infty\te^{-xt}\frac{t^{-\theta}}{\Gamma(1-\theta)}\td t,\] we have
\[
x^{a-3+\theta}(-1)^mR_{k,m}(x)=\frac{|B_{2m+2}|}{(2m+2)!}\int_0^\infty\te^{-xt}J_\theta(t)\td t,
\]
where
\[
J_\theta(t)=\frac{1}{\Gamma(1-\theta)}\int_0^t\frac{\varphi^{(a-2)}(s)}{(t-s)^\theta}\td s.
\]
So $D_{k,m}\ge a-3+\theta$ if and only if $J_\theta\ge0$ on $(0,\infty)$. By~\eqref{eq:hclosed}, the function $J_\theta$ is an explicit series of elementary integrals. We evaluated it at $41$ logarithmically spaced points $t\in[10^{-1},10^4]$, truncating the series after $59$ terms, and located the threshold for $\theta$ by bisection. For the pairs $(k,m)=(-1,1)$, $(0,1)$, and $(1,1)$, where $D_{k,1}=a-2$ is known~\cite{MahmoudQi, XuCen}, we found $J_\theta\ge0$ for all $\theta\le0.99$, as expected. For the other pairs, we obtained the values in Table~\ref{tab:deg}.

\begin{table}[ht]
\centering
\caption{Numerical values of $D_{k,m}=\deg_{\mathrm{cm}}^x[(-1)^mR_{k,m}(x)]$, together with the bounds of Theorem~\ref{thm:degree} and the values conjectured in~\eqref{eq:qi-conj}.}\label{tab:deg}
\renewcommand{\arraystretch}{1.3}
\begin{tabular}{@{}lllll@{}}
\toprule
$(k,m)$ & Notation of~\cite{MahmoudQi} & Theorem~\ref{thm:degree} & Conjectured & Numerical\\
\midrule
$(2,1)$ & $(-1)^3R_1'''$ & $[3,4)$ & $4$ & $3.94$--$3.96$\\
$(-1,2)$ & $R_2$ & $[2,3)$ & $2$ & $2.86$--$2.89$\\
$(0,2)$ & $-R_2'$ & $[3,4)$ & $3$ & $3.79$--$3.81$\\
$(1,2)$ & $R_2''$ & $[4,5)$ & $4$ & $4.74$--$4.77$\\
$(3,2)$ & $R_2^{(4)}$ & $[6,7)$ & $6$ & $6.63$--$6.66$\\
$(-1,3)$ & $R_3$ & $[4,5)$ & $4$ & $4.71$--$4.73$\\
$(0,3)$ & $-R_3'$ & $[5,6)$ & $5$ & $5.65$--$5.67$\\
\bottomrule
\end{tabular}
\end{table}

These computations are not proofs, but they indicate that, for $m\ge2$, the degree $D_{k,m}$ is strictly larger than the value $a-3$ conjectured in~\eqref{eq:qi-conj}, and that it is not an integer. We therefore pose the following problem.

\begin{conjecture}
For $k\in\{-1,0\}\cup\N$ and $m\ge2$, we have $a-3<D_{k,m}<a-2$. The same holds for $m=1$ and $k\ge2$.
\end{conjecture}

\section{An open problem}\label{sec:conj}

In this section, we discuss the following conjecture, which is the natural common strengthening of Theorem~\ref{thm:mainm0} and Corollary~\ref{cor:order2}.

\begin{conjecture}\label{conj:main}
For all $k\in\{-1,0\}\cup\N$ and $m\in\N_0$, the function $-\ln T_{k,m}$ is completely monotonic on $(0,\infty)$; equivalently, $\frac{1}{T_{k,m}}$ is logarithmically completely monotonic on $(0,\infty)$.
\end{conjecture}

By Theorem~\ref{thm:mainm0}, Conjecture~\ref{conj:main} holds for $m=0$ and $k\in\{-1,0,1\}$. By Corollary~\ref{cor:order2}, the inequalities $(-1)^n[-\ln T_{k,m}]^{(n)}>0$ hold for $n\in\{0,1,2\}$ and all $k$ and $m$. By Theorem~\ref{thm:stieltjes}, the analogous statement in the variable $s=x^{-2}$ is true: $\Phi_{k,m}$ is logarithmically completely monotonic.
\par
We computed the derivatives $(-1)^n[-\ln T_{k,m}]^{(n)}$ for $1\le n\le8$, with $40$ to $100$ significant digits, from the definitions~\eqref{eq:R-1}--\eqref{eq:T}, on grids covering $x\in[0.005,40]$, for $(k,m)\in\{-1,0,1,3\}\times\{0,1,3\}$. All of them were positive. For orders $0$ to $6$, we also found positive values for $k\in\{10,20\}$ with $m=0$ and for $k\in\{10,30\}$ with $m=1$.

\subsection{Reformulations}
By Lemma~\ref{lem:stieltjes}\eqref{st3} applied to $\Phi_{k,m}$ and the substitution $s=x^{-2}$, there exists $\eta=\eta_{k,m}\colon(0,\infty)\to[0,1]$ such that
\begin{equation}\label{eq:eta}
[\ln T_{k,m}(x)]'=\frac{2}{x}\int_0^\infty\eta\biggl(\frac{\mu}{x^2}\biggr)\frac{\td\mu}{(1+\mu)^2}=2x\int_0^\infty\frac{\eta(\lambda)}{(1+\lambda x^2)^2}\td\lambda,\quad x>0.
\end{equation}
Conjecture~\ref{conj:main} asks whether the right-hand side of~\eqref{eq:eta} is completely monotonic in $x$. For $\eta\equiv1$, it equals $\frac{2}{x}$.

\begin{proposition}\label{prop:sine}
Let $k\in\{-1,0\}\cup\N$ and $m\in\N_0$, and, for $\omega>0$, let $\Theta_{k,m}(\omega)=\arg T_{k,m}(\ti\omega)$, which lies in $[0,\pi]$. Then
\[
[\ln T_{k,m}(x)]'=\int_0^\infty\te^{-xt}\rho_{k,m}(t)\td t,
\]
where
\[
\rho_{k,m}(t)=\frac{2t}{\pi}\int_0^\infty\Theta_{k,m}(\omega)\sin(t\omega)\td\omega.
\]
Hence Conjecture~\ref{conj:main} holds for $(k,m)$ if and only if the sine transform of $\Theta_{k,m}$ is nonnegative on $(0,\infty)$. This is the case, in particular, if $\Theta_{k,m}$ is nonincreasing on $(0,\infty)$.
\end{proposition}

\begin{proof}
For the Stieltjes function $\Phi_{k,m}$, the function $\eta$ in Lemma~\ref{lem:stieltjes}\eqref{st3} is given by the boundary values of the argument on the cut~\cite[Chapter~6]{SSV}; in terms of $T_{k,m}$, this reads $\eta(\omega^{-2})=\frac{1}{\pi}\Theta_{k,m}(\omega)$. Substitute $\lambda=\omega^{-2}$ in the second expression of~\eqref{eq:eta}, and use
\[
\int_0^\infty t\sin(\omega t)\te^{-xt}\td t=\frac{2x\omega}{(x^2+\omega^2)^2}.
\]
Fubini's theorem applies because $\Theta_{k,m}$ is bounded and decays exponentially as $\omega\to\infty$. Indeed, by~\eqref{eq:mixture2}, the imaginary part of $T_{k,m}(\ti\omega)$ is a constant multiple of $\omega^{a}\sum_{j=1}^\infty j^k\te^{-2\pi j\omega}$, while its real part tends to $1$.
\par
The equivalence follows from~\eqref{eq:bernstein}, the uniqueness of the Laplace transform, and $-\ln T_{k,m}>0$. Finally, for nonincreasing $\Theta_{k,m}\ge0$ with $\Theta_{k,m}(\infty)=0$, the sine transform is nonnegative by the second mean value theorem.
\end{proof}

\begin{theorem}\label{thm:phase}
Let $k\in\{-1,0\}\cup\N$ and $m\in\N_0$, and suppose that $\eta_{k,m}$ is nondecreasing on $(0,\infty)$, equivalently, that $\Theta_{k,m}$ is nonincreasing on $(0,\infty)$. Then
\begin{enumerate}
\item
we have
\[
[\ln T_{k,m}(x)]'=2\int_{(0,\infty)}\frac{\td\eta_{k,m}(\lambda)}{x(1+\lambda x^2)},\quad x>0,
\]
and $-\ln T_{k,m}$ is completely monotonic on $(0,\infty)$;
\item
the function \[\Phi_{k,m}(s)=\exp\biggl[-\int_{(0,\infty)}\ln\biggl(1+\frac{s}{\lambda}\biggr)\td\eta_{k,m}(\lambda)\biggr]\] is the Laplace transform of a generalized gamma convolution with Thorin measure $\td\eta_{k,m}$.
\end{enumerate}
\end{theorem}

\begin{proof}
By Theorem~\ref{thm:dsigns}, we have $\int_0^1\frac{\eta(\lambda)}{\lambda^2}\td\lambda<\infty$, so a nondecreasing $\eta$ satisfies $\eta(0^+)=0$. Write \[\eta\biggl(\frac{\mu}{x^2}\biggr)=\int_{(0,\mu/x^2]}\td\eta(\nu)\] in~\eqref{eq:eta} and use Fubini's theorem:
\[
[\ln T_{k,m}(x)]'=\frac{2}{x}\int_{(0,\infty)}\td\eta(\nu)\int_{\nu x^2}^\infty\frac{\td\mu}{(1+\mu)^2}=2\int_{(0,\infty)}\frac{\td\eta(\nu)}{x(1+\nu x^2)}.
\]
Since
\[
\frac{1}{x(1+\nu x^2)}=\int_0^\infty\te^{-xt}\biggl[1-\cos\frac{t}{\sqrt\nu}\biggr]\td t
\]
is completely monotonic in $x$, and $-\ln T_{k,m}>0$, this proves~(1). For~(2), integrate \[-[\ln\Phi(s)]'=\int_{(0,\infty)}\frac{\td\eta(\lambda)}{s+\lambda},\] which follows from the same computation, from $0$ to $s$.
\end{proof}

We computed $\Theta_{k,m}$ from the definitions~\eqref{eq:R-1}--\eqref{eq:T}, continued analytically to $x=\ti y$, with $60$ significant digits, at $41$ logarithmically spaced points $y\in[10^{-2},10^2]$ for the $20$ pairs $(k,m)\in\{-1,0,1,2,4\}\times\{0,1,2,4\}$. In all cases, $\Theta_{k,m}$ was nonincreasing, decreasing from $\pi\eta_{k,m}(\infty)$, which equals $\pi$ for $m\in\N$ and $\frac{\pi}{2}$ for $m=0$, to $0$.

\subsection{The single-mode case}
By~\eqref{eq:mixture2}, the function $T_{k,m}$ is the mixture
\[
T_{k,m}(x)=\sum_{j=1}^\infty p_{m,j}\tau_a(\omega_jx),\quad\tau_a(x)=\E\biggl[\frac{x^2}{x^2+G_a^2}\biggr],
\]
of rescaled single modes $\tau_a$. Each single mode satisfies the conclusion of Conjecture~\ref{conj:main}.

\begin{proposition}\label{prop:singlemode}
For $a>0$, the function $-\ln\tau_a$ is completely monotonic on $(0,\infty)$.
\end{proposition}

\begin{proof}
Let $Y\sim\mathrm{Exp}(1)$ be independent of $G_a$. Then \[\tau_a(s^{-1/2})=\E\bigl[\te^{-sYG_a^2}\bigr].\] Gamma random variables are hyperbolically completely monotone; this class is closed under powers $X^q$ with $|q|\ge1$ and under products of independent random variables, and it is contained in the class of generalized gamma convolutions~\cite{Bondesson}. Hence $YG_a^2$ is a generalized gamma convolution, so the associated function $\eta$ is nondecreasing. Since \[\tau_a(s^{-1/2})=\E\biggl[\frac{1}{1+sG_a^2}\biggr]\] is also a Stieltjes function, the argument in the proof of Theorem~\ref{thm:phase}(1) applies verbatim.
\end{proof}

\begin{remark}
Neither generalized gamma convolutions nor reciprocals of logarithmically completely monotonic functions are closed under mixtures, so Proposition~\ref{prop:singlemode} does not imply Conjecture~\ref{conj:main}. One route to the phase condition of Theorem~\ref{thm:phase} would be through hyperbolic complete monotonicity: by~\eqref{eq:mixture2}, we have \[\Phi_{k,m}(s)=\E\bigl[\te^{-sYV^2}\bigr]\] with $Y\sim\mathrm{Exp}(1)$ independent of $V=\frac{G_a}{\omega_J}$, whose density is proportional to $v^{a-1}\sum_{j=1}^\infty j^k\te^{-2\pi jv}$. If $V$ were hyperbolically completely monotone, then $YV^2$ would be a generalized gamma convolution. However, a numerical test indicates that $\sum_{j=1}^\infty j^k\te^{-jv}$ is not hyperbolically completely monotone for $k\in\N_0$, so this route fails.
\par
In the limit $k\to\infty$, we have $T_{k,m}(x)\approx h_m\bigl(\frac{a}{x}\bigr)$, and $-\ln h_m\bigl(\frac1x\bigr)$ appears numerically to be completely monotonic. In this limit, however, the phase $\Theta_{k,m}$ approaches an indicator function of a union of intervals and is not monotone. So the sine-transform criterion of Proposition~\ref{prop:sine} is genuinely weaker than the phase criterion of Theorem~\ref{thm:phase}.
\par
Finally, a natural stronger statement is false. The function
\[
\varepsilon_{k,m}(x)=x[\ln T_{k,m}(x)]'
\]
is decreasing by Corollary~\ref{cor:order2}. If it were completely monotonic, then the derivative $[\ln T_{k,m}(x)]'=\frac{\varepsilon_{k,m}(x)}{x}$ would be completely monotonic, which would prove Conjecture~\ref{conj:main}. Numerically, $\varepsilon_{k,m}$ appears to be completely monotonic for the pairs $(k,m)=(-1,0)$, $(-1,1)$, and $(0,1)$, but it is not completely monotonic for the pairs $(k,m)=(2,0)$, $(1,2)$, and $(3,1)$: its derivatives of orders $2$ to $5$ have the wrong sign near $x=0.1$.
\end{remark}

\section*{Declarations}

\paragraph{\bf Authors' Contributions}
The author was solely responsible for the conception, analysis, and preparation of the manuscript.

\paragraph{\bf Funding}
The author was partially supported by the Natural Science Foundation of Inner Mongolia Autonomous Region (Grant No.~2025QN01041) and by the Youth Project of Hulunbuir City for Basic Research and Applied Basic Research (Grant No.~GH2024020).

\paragraph{\bf Acknowledgements}
Not applicable.

\paragraph{\bf Institutional Review Board Statement}
Not applicable.

\paragraph{\bf Informed Consent Statement}
Not applicable.

\paragraph{\bf Ethical Approval}
The conducted research is not related to either human or animal use.

\paragraph{\bf Availability of Data and Material}
Data sharing is not applicable to this article as no new data were created or analyzed in this study.

\paragraph{\bf Competing Interests}
The author declares no competing interests.

\paragraph{\bf Use of AI Tools Declaration}
The author used Claude (Anthropic) as an assistive tool for drafting, editing, typesetting, and checking mathematical arguments; the author independently verified all mathematical results and take full responsibility for the content.


\begin{thebibliography}{99}

\bibitem{abram}
Milton Abramowitz and Irene A. Stegun (eds.), \emph{Handbook of mathematical functions with formulas, graphs, and mathematical tables}, National Bureau of Standards Applied Mathematics Series, vol.~55, 10th printing, U.S. Government Printing Office, Washington, DC, 1972.

\bibitem{AG}
Mohammad Abu-Ghuwaleh, \emph{Taylor tail renormalization theory: exact shift linearization, orbit rigidity, and asymptotic fingerprints of analytic power series}, Preprints.org (2026), 20 pp. DOI: \url{https://doi.org/10.20944/preprints202603.1835.v1}.

\bibitem{Alzer}
Horst Alzer, \emph{On some inequalities for the gamma and psi functions}, Math. Comp. \textbf{66} (1997), no.~217, 373\nobreakdash--389. DOI: \url{https://doi.org/10.1090/S0025-5718-97-00807-7}.

\bibitem{Berg}
Christian Berg, \emph{Integral representation of some functions related to the gamma function}, Mediterr. J. Math. \textbf{1} (2004), no.~4, 433\nobreakdash--439. DOI: \url{https://doi.org/10.1007/s00009-004-0022-6}.

\bibitem{Bondesson}
Lennart Bondesson, \emph{Generalized gamma convolutions and related classes of distributions and densities}, Lecture Notes in Statistics, vol.~76, Springer-Verlag, New York, 1992.

\bibitem{Karlin}
Samuel Karlin, \emph{Total positivity}, Vol.~I, Stanford University Press, Stanford, CA, 1968.

\bibitem{KP2009}
Stamatis Koumandos and Henrik L. Pedersen, \emph{Completely monotonic functions of positive order and asymptotic expansions of the logarithm of Barnes double gamma function and Euler's gamma function}, J. Math. Anal. Appl. \textbf{355} (2009), no.~1, 33\nobreakdash--40. DOI: \url{https://doi.org/10.1016/j.jmaa.2009.01.042}.

\bibitem{Koumandos}
Stamatis Koumandos, \emph{Remarks on some completely monotonic functions}, J. Math. Anal. Appl. \textbf{324} (2006), no.~2, 1458\nobreakdash--1461. DOI: \url{https://doi.org/10.1016/j.jmaa.2005.12.017}.

\bibitem{MahmoudQi}
Mansour Mahmoud and Feng Qi, \emph{Bounds for completely monotonic degrees of remainders in asymptotic expansions of the digamma function}, Math. Inequal. Appl. \textbf{25} (2022), no.~1, 291\nobreakdash--306. DOI: \url{https://doi.org/10.7153/mia-2022-25-17}.

\bibitem{Niculescu}
Constantin P. Niculescu, \emph{Convexity according to the geometric mean}, Math. Inequal. Appl. \textbf{3} (2000), no.~2, 155\nobreakdash--167. DOI: \url{https://doi.org/10.7153/mia-03-19}.

\bibitem{Qi2015-MIA}
Feng Qi, \emph{Properties of modified Bessel functions and completely monotonic degrees of differences between exponential and trigamma functions}, Math. Inequal. Appl. \textbf{18} (2015), no.~2, 493\nobreakdash--518. DOI: \url{https://doi.org/10.7153/mia-18-37}.

\bibitem{Qi203391}
Feng Qi, \emph{Completely monotonic degree of a function involving trigamma and tetragamma functions}, AIMS Math. \textbf{5} (2020), no.~4, 3391\nobreakdash--3407. DOI: \url{https://doi.org/10.3934/math.2020219}.

\bibitem{Qi-ArabJ}
Feng Qi, \emph{Bounds for completely monotonic degree of a remainder for an asymptotic expansion of the trigamma function}, Arab J. Basic Appl. Sci. \textbf{28} (2021), no.~1, 314\nobreakdash--318. DOI: \url{https://doi.org/10.1080/25765299.2021.1962060}.

\bibitem{Qi-CR}
Feng Qi, \emph{Decreasing properties of two ratios defined by three and four polygamma functions}, C. R. Math. Acad. Sci. Paris \textbf{360} (2022), 89\nobreakdash--101. DOI: \url{https://doi.org/10.5802/crmath.296}.

\bibitem{QiB}
Feng Qi, \emph{On normalized remainders in the Maclaurin series of the generating function for the Bernoulli numbers}, Preprints.org (2026). DOI: \url{https://doi.org/10.20944/preprints202611.2095.v1}.

\bibitem{Qi-chapter}
Feng Qi, \emph{Theory of normalized remainders in Taylor series expansions}, Contemporary approaches to approximation of operators---approximation theory and mathematical methods (Gradimir V. Milovanovi\'c and Vijay Gupta, eds.), Trends in Mathematics, Birkh\"auser, Cham, 2026, Chapter~12. DOI: \url{https://doi.org/10.1007/978-3-032-38767-7_12}.

\bibitem{Qi-Liu}
Feng Qi and Ai-Qi Liu, \emph{Completely monotonic degrees for a difference between the logarithmic and psi functions}, J. Comput. Appl. Math. \textbf{361} (2019), 366\nobreakdash--371. DOI: \url{https://doi.org/10.1016/j.cam.2019.05.001}.

\bibitem{comgam1}
Feng Qi and Chao-Ping Chen, \emph{A complete monotonicity property of the gamma function}, J. Math. Anal. Appl. \textbf{296} (2004), no.~2, 603\nobreakdash--607. DOI: \url{https://doi.org/10.1016/j.jmaa.2004.04.026}.

\bibitem{Rudin-3rd-1987}
Walter Rudin, \emph{Real and complex analysis}, 3rd ed., McGraw-Hill Book Co., New York, 1987.

\bibitem{SSV}
Ren\'e L. Schilling, Renming Song, and Zoran Vondra\v{c}ek, \emph{Bernstein functions}, 2nd ed., De Gruyter Studies in Mathematics, vol.~37, Walter de Gruyter \& Co., Berlin, 2012. DOI: \url{https://doi.org/10.1515/9783110269338}.

\bibitem{WW}
Edmund T. Whittaker and George N. Watson, \emph{A course of modern analysis}, 4th ed., Cambridge University Press, Cambridge, 1927.

\bibitem{Widder}
David V. Widder, \emph{The Laplace transform}, Princeton Mathematical Series, vol.~6, Princeton University Press, Princeton, NJ, 1941.

\bibitem{XuCen}
Ai-Min Xu and Zhong-Di Cen, \emph{Qi's conjectures on completely monotonic degrees of remainders of asymptotic formulas of di- and trigamma functions}, J. Inequal. Appl. \textbf{2020}, Paper No.~83, 10 pp. DOI: \url{https://doi.org/10.1186/s13660-020-02345-5}.

\bibitem{ZYQ}
Gui-Zhi Zhang, Zhen-Hang Yang, and Feng Qi, \emph{On normalized tails of series expansion of generating function of Bernoulli numbers}, Proc. Amer. Math. Soc. \textbf{153} (2025), no.~1, 131\nobreakdash--141. DOI: \url{https://doi.org/10.1090/proc/16877}.

\end{thebibliography}
\end{document}